\documentclass[11pt]{article}
\usepackage{}
\usepackage{amsfonts}
\usepackage{amssymb}
\usepackage{amsmath}
\usepackage{xcolor}
\usepackage{dutchcal}
\usepackage{mathrsfs}

\AtBeginDocument{
	\setlength{\abovedisplayskip}{6pt plus 2pt minus 2pt}
	\setlength{\belowdisplayskip}{6pt plus 2pt minus 2pt}
	\setlength{\abovedisplayshortskip}{0pt plus 2pt}
	\setlength{\belowdisplayshortskip}{4pt plus 2pt minus 2pt}
}

\def\sqr#1#2{{\vcenter{\vbox{\hrule height.#2pt
              \hbox{\vrule width.#2pt height#1pt \kern#1pt \vrule
width.#2pt}
              \hrule height.#2pt}}}}
\def\signed #1{{\unskip\nobreak\hfil\penalty50
              \hskip2em\hbox{}\nobreak\hfil#1
              \parfillskip=0pt \finalhyphendemerits=0 \par}}
\def\endpf{\signed {$\sqr69$}}
\def\3n{\negthinspace \negthinspace \negthinspace }
\def\2n{\negthinspace \negthinspace }
\def\1n{\negthinspace }
\def\ns{\noalign{\smallskip} }
\def\ns{\noalign{\medskip} }

\def\no{\noindent}

\def\({\Big (}
\def\){\Big )}
\def\[{\Big[}
\def\]{\Big]}

\def\bel{\begin{equation}\label}
\def\ee{\end{equation}}
\def\bea{\begin{eqnarray}}
\def\eea{\end{eqnarray}}
\def\bt{\begin{theorem}}
\def\et{\end{theorem}}
\def\bc{\begin{corollary}}
\def\ec{\end{corollary}}
\def\bl{\begin{lemma}}
\def\el{\end{lemma}}
\def\bp{\begin{proposition}}
\def\ep{\end{proposition}}
\def\br{\begin{remark}}
\def\er{\end{remark}}
\def\ba{\begin{array}}
\def\ea{\end{array}}
\def\bd{\begin{definition}}
\def\ed{\end{definition}}

\newtheorem{lemma}{Lemma}[section]
\newtheorem{remark}{Remark}[section]
\newtheorem{example}{Example}[section]
\newtheorem{theorem}{Theorem}[section]
\newtheorem{corollary}{Corollary}[section]

\newtheorem{definition}{Definition}[section]
\newtheorem{proposition}{Proposition}[section]

\makeatletter
   
   \@addtoreset{equation}{section}
\makeatother

\begin{document}

\title{\bf   Optimal control problems with state constraints  for quasi-linear parabolic
equations and their linear  approximations\thanks{This work was partially supported by the National Key R\&D Program of China
under grants 2023YFA1009002 and 2024YFA1013400, the NSF of China under grant 12371444, and the
New Cornerstone Investigator Program.}}

\author{Xu Liu\thanks{School of Mathematics and Statistics, Northeast Normal
University, Changchun 130024, China.   E-mail:
liux216@nenu.edu.cn.} \quad Meisai Wang\thanks{Corresponding author.  School of Mathematics and Statistics, Northeast Normal
University, Changchun 130024, China.   E-mail: wangms901@nenu.edu.cn.
} \quad and \quad  Xu Zhang\thanks{School of Mathematics and New Cornerstone Science Laboratory,  Sichuan University,
Chengdu  610064, China. E-mail address: zhang\_xu@scu.edu.cn.}}

\date{}

\maketitle

\begin{abstract}
This paper investigates a class of optimal control problems for quasi-linear parabolic equations with terminal state constraints and analyzes their quantitative relationship with linear-quadratic optimal control problems. Given a stationary solution to the nonlinear system, when the initial data, the state-tracking target in the cost functional, and the terminal state constraint target all deviate slightly from this stationary solution in appropriate Sobolev spaces, the nonlinear optimal control problem can be effectively approximated by a linear-quadratic optimal control problem; that is, the differences between the optimal controls and those between the optimal states are higher-order infinitesimals with respect to the prescribed small deviations. Moreover, when both optimal controls  lie in the interior of the control set, a sharp second-order approximation for the optimal pairs is established.
\end{abstract}

\medskip

\no{\bf Key Words}. Quasi-linear parabolic equation, linear parabolic equation, optimal control problem,
 terminal state constraint

\medskip

\no{\bf AMS subject classifications}.  35K59, 49J20, 49K20, 93C20.

\date{}
\maketitle

\section{Introduction and main results}

This paper investigates the quantitative relationship between optimal control problems with state constraints for quasi-linear parabolic equations and their corresponding linear-quadratic (LQ) problems. 

Let  $T>0$,  $n\in\mathbb N$, and let $\Omega \subseteq \mathbb{R}^n$ be a   bounded domain
with a smooth  boundary $\Gamma$.
Set $Q=\Omega\times(0,T)$ and $\Sigma=\Gamma\times(0,T)$.
Assume that $\omega\subseteq \Omega$  is a nonempty open subset, and let
$\chi_{\omega}$ denote its characteristic function. We consider the following controlled quasi-linear parabolic equation:
\begin{eqnarray}\label{aeq11}
	\left\{
	\begin{array}{ll}
		y_t-\sum\limits_{i,j=1}^{n}(a^{i j}(y, \nabla y)y_{x_i})_{x_j}+f(y, \nabla y)=\chi_{\omega} u &\mbox{ in }Q, \\ \ns
		y=0 &\mbox{ on }\Sigma, \\ \ns
		y(x, 0)=y_0(x) &\mbox{ in }\Omega, 
	\end{array}
	\right.
\end{eqnarray}
where $u$ is the control  variable, $y$ is the state variable,
and $y_0$ is a given initial datum. Assume that 
$f(\cdot) \in C^2(\mathbb R^{1+n})$,   and that $a^{i j}(\cdot)\in C^3(\mathbb R^{1+n})$ satisfy
$a^{i j}=a^{j i}$ for  $i, j=1, \cdots, n$.  Moreover, there exists a positive constant $\rho_1^*$ such that
$$
\sum\limits_{i,j=1}^n a^{i j}(s, r)\zeta_i\zeta_j\geq \rho_1^* |\zeta|^2, \quad
\forall\ (s, r,  \zeta)=(s, r_1, \cdots, r_n, \zeta_1, \cdots, \zeta_n)\in \mathbb{R}^{1+2n}.
$$

For $p>n+2$, suppose that $y_e\in W^{2, p}(\Omega)\cap W^{1, p}_0(\Omega)$ is the stationary solution 
to the system (\ref{aeq11}), that is, for some $u_e\in L^p(\omega)$, it satisfies 
\begin{eqnarray}\label{aeq11s}
	\left\{
	\begin{array}{ll}
		-\sum\limits_{i,j=1}^{n}(a^{i j}(y_e, \nabla y_e)y_{e, x_i})_{x_j}+f(y_e, \nabla y_e)=\chi_{\omega} u_e &\mbox{ in }\Omega, \\ \ns
		y_e=0 &\mbox{ on }\Gamma. 
	\end{array}
	\right.
\end{eqnarray}
For example, if $f({0, {\bf 0}})=0$, then $y_e\equiv 0$ is a stationary solution with $u_e\equiv 0$. 

In what follows, via zero extension, any function in $L^p(\omega)$,  $L^p(\omega\times(0, T))$, or $C^\infty_0(\omega)$
is identified with a function in $L^p(\Omega)$,  $L^p(\Omega\times(0, T))$, or $C^\infty_0(\Omega)$, respectively.
Moreover, for a differentiable function $\mathbb{F} : \mathbb{R}\times\mathbb{R}^n \rightarrow \mathbb{R}$, we denote by 
$\mathbb{F}_y$  the partial derivative of  $\mathbb{F}= \mathbb{F}(y, \zeta)=\mathbb{F}(y, \zeta_1, \cdots, \zeta_n)$ with respect to the first variable, and by 
$\nabla_\zeta \mathbb{F}$ its gradient with respect to the remaining variables. We write $\mathbb{F}_{\zeta_k}$ for the partial derivative of 
$\mathbb{F}$ with respect to $\zeta_k$, for $k=1,\ldots,n$.

 We introduce the following linearized equation of the system \eqref{aeq11}
around $y_e$:
\begin{eqnarray}\label{aeq11L}
	\left\{
	\begin{array}{ll}
		Y_t-\sum\limits_{i, j=1}^{n}\Big\{
		a^{i j}(y_e, \nabla y_e)Y_{x_i} & \\ \ns
		\quad\quad\quad\quad\quad+\Big[
		a^{i j}_y(y_e, \nabla y_e)(Y-y_e)
		+\nabla_\zeta a^{ij}(y_e, \nabla y_e)\cdot \nabla(Y-y_e)
		\Big]y_{e, x_i}\Big\}_{x_j} & \\ \ns
	\quad+f(y_e, \nabla y_e)
	+f_y(y_e, \nabla y_e)(Y-y_e)+\nabla_\zeta f(y_e, \nabla y_e)
	\cdot \nabla(Y-y_e)=\chi_{\omega} v &\mbox{ in }Q, \\ \ns
		Y=0 &\mbox{ on }\Sigma, \\ \ns
		Y(x, 0)=y_0(x) &\mbox{ in }\Omega,
	\end{array}
	\right.
\end{eqnarray}
where $v$ is the control  variable and $Y$ is the state variable.  To ensure the well-posedness of  this linearized equation,
we  assume that 
there exists a positive constant $\rho_2^*$ such that
\begin{eqnarray}\label{positive definite}
\begin{array}{ll}
&\displaystyle\sum\limits_{i, j=1}^n 
\Big[a^{i j}(y_e(x), \nabla y_e(x))+
\sum\limits_{k=1}^{n} a^{k j}_{\zeta_i}(y_e(x), \nabla y_e(x)) y_{e, x_k}(x)
\Big]\zeta_i\zeta_j\geq \rho_2^* |\zeta|^2, \\ \ns
&\quad\quad\quad\quad\quad\quad\quad\quad\quad\quad\quad\quad\quad\quad\quad
\forall\ (x,  \zeta)=(x, \zeta_1, \cdots, \zeta_n)\in \overline{\Omega}\times\mathbb{R}^{n}.
\end{array}
\end{eqnarray}
Indeed, under the assumption (\ref{positive definite}), 
the linearized system (\ref{aeq11L}) is a second-order uniformly parabolic linear equation. 
Then by the $L^p$ theory for strong solutions of linear parabolic equations and 
the Sobolev embedding theorem, for any $y_0\in W^{2, p}(\Omega)\cap H^1_0(\Omega)$ and $v\in L^p(\omega\times(0, T))$, (\ref{aeq11L}) admits a unique solution 
$Y\in W^{2, 1}_p(Q)\cap C^{1, 0}(\overline{Q})$. Moreover, 
$$
|Y-y_e|_{W^{2, 1}_p(Q)}+|Y-y_e|_{C^{1, 0}(\overline{Q})}\leq C_1
\big(|y_0-y_e|_{W^{2, p}(\Omega)}+|v-u_e|_{L^p(\omega\times(0, T))}\big), 
$$
where $C_1$ depends on $y_e$, $u_e$, 
$n$, $T$, $\Omega$, $\omega$, $p$, $a^{i j}$ and $f$, and its value may vary from line to line.

Especially, when $f(0, {\bf 0})=0$,  $y_e\equiv 0$,  $a^{ij}(0, {\bf 0})=1$ for $i=j$,  
and $a^{ij}(0, {\bf 0})=0$ for $i\neq j$, 
(\ref{aeq11L}) becomes the following equation: 
     \begin{eqnarray}\label{aeq1*}
	\left\{
	\begin{array}{ll}
		Y_t-\Delta Y+f_y(0, {\bf 0})Y+\nabla_\zeta f(0, {\bf 0})\cdot\nabla Y=\chi_{\omega} v &\mbox{ in }Q, \\ \ns
		Y=0 &\mbox{ on }\Sigma, \\ \ns
		Y(x, 0)=y_0(x) &\mbox{ in }\Omega.
	\end{array}
	\right.
\end{eqnarray}
For a sufficiently small positive constant $\rho_0$,  we define the admissible control set  as
$$
\mathcal{U}^0_{ad}=\Big\{\ u\in L^p(\omega\times(0, T))\ \big|\ |u|_{L^p(\omega\times(0, T))}\leq\rho_0\ \Big\},
$$
and  the   cost functionals  on $\mathcal{U}^0_{ad}$ by:
$$
J_1(u(\cdot))=\frac{\alpha}{2}\displaystyle\int_Q |y(x, t)-y_d(x, t)|^2 dxdt+
\frac{\beta}{2}\displaystyle\int^T_0\int_{\omega} |u(x, t)|^2 dxdt
$$
and
$$
J_2(v(\cdot))=\frac{\alpha}{2}\displaystyle\int_Q |Y(x, t)-y_d(x, t)|^2 dxdt+
\frac{\beta}{2}\displaystyle\int^T_0\int_{\omega} |v(x, t)|^2 dxdt,
$$
where $\alpha$ and $\beta$ are two positive constants, $y_d\in L^{p}(Q)$ is a given state-tracking  
target,
and $y$ and $Y$ are the  solutions to (\ref{aeq11}) and (\ref{aeq1*}) associated with $u$ and $v$ in
$\mathcal{U}^0_{ad}$, respectively.

In \cite{LWZ},  we  considered  two optimal control problems without state constraints:
$$
{\bf (P_1)} \quad \min\limits_{u(\cdot)\in \mathcal{U}^0_{ad}} J_1(u(\cdot))
\quad\quad\mbox{ and }\quad\quad
{\bf (P_2)} \quad \min\limits_{v(\cdot)\in \mathcal{U}^0_{ad}} J_2(v(\cdot)).
$$
 A quantitative comparison between the optimal control problems ${\bf (P_1)}$ and 
 ${\bf (P_2)}$ was  given in \cite{LWZ}.  It was  proven that  the optimal controls for ${\bf (P_1)}$ and 
 ${\bf (P_2)}$   not only optimize the cost functionals
$J_1$ and $J_2$, respectively, but also ensure that the error between their associated state trajectories is a higher-order infinitesimal with respect to the given small data. This indicates that, in some sense, one may approximate  the optimal control problem
${\bf(P_1)}$ for the quasi-linear parabolic equation \eqref{aeq11} by an LQ problem.

Many practical optimal control problems involve state constraints. For example,
 in the industrial  heat treatment of metals, 
  the  temperature distribution of a workpiece is controlled by regulating the furnace power 
  or the induction coil current. Designing a control strategy that minimizes energy 
  consumption while avoiding  cracking caused by excessive temperature gradients
   constitutes a typical optimal control problem; moreover, 
    requiring the workpiece to reach a uniform target temperature at the end of the process
     corresponds to  a terminal state constraint.  In the literature, there exist extensive works addressing optimal control problems with state constraints for parabolic
equations (e.g., \cite{BH, Fa, Fra, H, HY,  Li, Lions, Liu, Lou,  RZ, Tro, W, Wang}, and the references therein). 
The  purpose of this paper is  to  present a  linear-quadratic approximation for a quasi-linear 
 optimal control problem with  
state constraints,  and to provide quantitative error estimates between 
the associated optimal controls and optimal trajectories.  

In contrast to \cite{LWZ}, which deals with unconstrained optimal control problems under a smallness assumption near the zero equilibrium, the present paper focuses on optimal control problems with terminal state constraints. The given stationary solution $y_e$ is required only to satisfy condition (\ref{positive definite}) and need not be small. Instead, only the deviation from this stationary solution is required to be small.

Next,  we formulate the optimal control problems with terminal state constraints. 
Given a   target  $y_T\in L^p(\Omega)$
 and a sufficiently small positive constant $\rho_1$ to be specified later, we define 
$$
\mathcal{U}_{ad}=\Big\{\ u\in L^p(\omega\times(0, T))\ 
\big|\ |u-u_e|_{L^p(\omega\times(0, T))}\leq\rho_1\ \Big\},
$$
together with   the deviation of the given data from the stationary solution $y_e$: 
$$\delta=|y_0-y_e|_{W^{2, p}(\Omega)}+|y_d-y_e|_{L^p(Q)}+|y_T-y_e|_{L^p(\Omega)}
 \  (\leq 1).$$ 
 In what follows,  for any $\varphi\in \mathcal{U}_{ad}$,  we denote by $y(\cdot, \cdot; \varphi)$ and 
$Y(\cdot, \cdot; \varphi)$ the solutions to (\ref{aeq11}) and (\ref{aeq11L}), respectively, corresponding 
 to 
$u=\varphi$ and $v=\varphi$.  
We fix  a $\kappa>0$, and define the admissible control sets:  
$$
\mathcal{U}^1_{ad}=\Big\{\ u\in \mathcal{U}_{ad}\ \big|\ |y(\cdot, T; u)-y_T(\cdot)|
_{L^2(\Omega)}\leq\kappa\delta\ \Big\}
$$
and 
$$
\mathcal{U}^2_{ad}=\Big\{\ v\in \mathcal{U}_{ad}\ \big|\ 
|Y(\cdot, T; v)-y_T(\cdot)|_{L^2(\Omega)}\leq\kappa\delta\ \Big\}.
$$

Further, we define  two    cost functionals on $\mathcal{U}_{ad}$   by:
$$
\hat{J}_1(u(\cdot))=\frac{\alpha}{2}\displaystyle\int_Q |y(x, t; u)-y_d(x, t)|^2 dxdt+
\frac{\beta}{2}\displaystyle\int^T_0\int_{\omega} |u(x, t)-u_e(x)|^2 dxdt
$$
and
$$
\hat{J}_2(v(\cdot))=\frac{\alpha}{2}\displaystyle\int_Q |Y(x, t; v)-y_d(x, t)|^2 dxdt+
\frac{\beta}{2}\displaystyle\int^T_0\int_{\omega} |v(x, t)-u_e(x)|^2 dxdt.
$$
Consider the following two optimal control problems with terminal state constraints:
$$
{\bf (\hat{P}_1)} \quad \min\limits_{u(\cdot)\in \mathcal{U}^1_{ad}} \hat{J}_1(u(\cdot))
\quad\quad\mbox{ and }\quad\quad
{\bf (\hat{P}_2)} \quad \min\limits_{v(\cdot)\in \mathcal{U}^2_{ad}} \hat{J}_2(v(\cdot)).
$$

In  the optimal control problems $
{\bf (\hat{P}_1)}$ and  $
{\bf (\hat{P}_2)}$,  the terminal state constraint requires the solutions at the terminal time  to
 lie in the closed ball of radius  $\kappa\delta$ centered at $y_T$ in $L^2(\Omega)$. 
 Note that the radius in the constraint set 
 depends on $\delta$;  otherwise, the state constraint may be trivial. Indeed, 
 if we define 
 $$\mathcal{U}^{\sigma}_{ad}=\Big\{\ u\in \mathcal{U}_{ad}\ \big|\ |y(\cdot, T; u)-y_T(\cdot)|
_{L^2(\Omega)}\leq\sigma\ \Big\},\ \mbox{for a fixed constant } \sigma
\  (\mbox{independent of }\delta), $$
then, 
when $\delta$ and $\rho_1$ are sufficiently small, 
by the local well-posedness result in Proposition \ref{Prop1}, for any $u\in\mathcal{U}_{ad}$,  
\begin{eqnarray*}
&&|y(\cdot, T; u)-y_T(\cdot)|
_{L^2(\Omega)}\leq |y(\cdot, T; u)-y_e(\cdot)|
_{L^2(\Omega)}+|y_e(\cdot)-y_T(\cdot)|
_{L^2(\Omega)}\\
&&\leq C_1\big(|y_0-y_e|
_{W^{2, p}(\Omega)}+|u-u_e|_{L^p(\omega\times(0, T))}\big)+|y_e-y_T|
_{L^2(\Omega)}\leq C_1(\delta+\rho_1)\leq \sigma.
\end{eqnarray*}
 This indicates that,  for every  control in  $\mathcal{U}_{ad}$, 
 the associated solution satisfies the state constraint, and the 
 corresponding optimal control problem  reduces to the unconstrained  case.

 To ensure  $\mathcal{U}^1_{ad}\neq\emptyset$ and $\mathcal{U}^2_{ad}\neq\emptyset$,  
 we impose the following assumption:
 $$
 {\bf (H)}\quad \mbox{ There exists a constant } c_0\in (0, \kappa) \mbox{ such that }
 |Y(\cdot, T; u_e)-y_T(\cdot)|_{L^2(\Omega)}\leq (\kappa-c_0)\delta. 
 $$
 Note that when $y_0=y_T=u_e=y_e\equiv 0$,  we have  $Y(\cdot, T; u_e)=y_T(\cdot)\equiv 0$, and thus, 
  the assumption ${\bf(H)}$ holds. 
 In the following, we give an example in which, the assumption ${\bf(H)}$ holds, and 
 the state constraints in $\mathcal{U}^1_{ad}$ and $\mathcal{U}^2_{ad}$ are not trivial, i.e., 
 $\mathcal{U}^1_{ad}\subsetneq\mathcal{U}_{ad}$ and 
 $\mathcal{U}^2_{ad}\subsetneq\mathcal{U}_{ad}$.
 The terminal constraints are not automatically satisfied by all controls in $\mathcal{U}_{ad}$.
 \begin{example}
 Let $T=1$, $a^{ij}(s, \zeta)=1+s^2$ for $i=j$, 
 $a^{ij}(s, \zeta)=0$ for $i\neq j$, $f(s, \zeta)\equiv 0$, and 
 $u_e=y_e=y_0=y_T\equiv 0$. Then $(\ref{aeq11})$ and $(\ref{aeq11L})$ 
 reduce, respectively, to the following equations $($subject to homogeneous Dirichlet 
  boundary condition and zero initial data$)$:
  $$
  y_t-\nabla\cdot\big((1+y^2)\nabla y\big)=\chi_{\omega}u\quad\mbox{ in } Q
  $$ 
  and 
  $$
  Y_t-\Delta Y=\chi_{\omega}v\quad\mbox{ in } Q.
  $$
  Choose $\varphi\in C^\infty_0(\omega)$ and extend it by zero to $\Omega$ 
  with $|\varphi|_{L^2(\Omega)}=1$. For $\varepsilon>0$, set 
  $y_d(x, t)=\displaystyle\frac{\varepsilon\varphi(x)}{|\varphi|_{L^p(\Omega)}}$. 
   Since $T=1$, we have $\delta=|y_d|_{L^p(Q)}=\varepsilon$. 
  For $0<c_0<\kappa$ and $\rho_1>0$,  we choose $\varepsilon=\delta$ sufficiently small such that 
  $$2\kappa\delta|\varphi-t\Delta\varphi|_{L^p(\omega\times(0, 1))}\leq\rho_1.$$

  For $u_e\equiv 0$, we have $Y(\cdot, \cdot; u_e)\equiv 0$. Hence,
  $$|Y(\cdot, T; u_e)-y_T(\cdot)|_{L^2(\Omega)}
  =0\leq (\kappa-c_0)\delta,$$
  which implies that ${\bf(H)}$ holds and $0\in \mathcal{U}^1_{ad}\cap \mathcal{U}^2_{ad}$.

  On the other hand, define
  $v(x, t)=2\kappa \delta\big[\varphi(x)-t\Delta\varphi(x)\big]$ in $Q$. 
  Then $|v-u_e|_{L^p(\omega\times(0, 1))}=2\kappa\delta
  |\varphi-t\Delta\varphi|_{L^p(\omega\times(0, 1))}\leq\rho_1$, 
  which shows that $v\in \mathcal{U}_{ad}$. 
  It is straightforward to verify  that $Y(x, t; v)=2\kappa\delta t \varphi(x)$ in $Q$, and hence, 
  $|Y(\cdot, 1; v)-y_T(\cdot)|_{L^2(\Omega)}=2\kappa\delta|\varphi|_{L^2(\Omega)}
  =2\kappa\delta>\kappa\delta$.

 By $(\ref{App22})$,  for $\varepsilon=\delta$ sufficiently small, 
 $$
 |y(\cdot, 1; v)-Y(\cdot, 1; v)|_{L^2(\Omega)}\leq C_1|v|^2_{L^p(\omega\times(0,1))}\leq 
4 C_1 \kappa^2\delta^2|\varphi-t\Delta\varphi|^2_{L^p(\omega\times(0, 1))}< \kappa\delta.
 $$
 Consequently, 
 $$|y(\cdot, 1; v)-y_T(\cdot)|_{L^2(\Omega)}\geq 
  |Y(\cdot, 1; v)-y_T(\cdot)|_{L^2(\Omega)}-|y(\cdot, 1; v)-Y(\cdot, 1; v)|_{L^2(\Omega)}
  > 2\kappa\delta-\kappa\delta=\kappa\delta.$$
 Therefore, $v\in \mathcal{U}_{ad}\setminus\big(\mathcal{U}^1_{ad}
 \cup\mathcal{U}^2_{ad} \big)$.
 \end{example}

\medskip

The first main result of this paper is stated as follows.
\begin{theorem}\label{th1}
Fix $\kappa>0$ and $c_0\in (0, \kappa)$, and assume that   ${\bf(H)}$ holds.  Then  there exist  positive constants $\rho^*$,  $\delta^*$ and $\theta^*\in (0, 1)$ such that for any  $\rho_1\leq \rho^*$ and  $\delta\leq \delta^*$, 
any optimal pair $(\bar{u}, \bar{y})$ of ${\bf (\hat{P}_1)}$ and the unique optimal pair 
$(\bar{v}, \bar{Y})$ of ${\bf (\hat{P}_2)}$ satisfy   
$$
|\bar{u}-\bar{v}|_{L^2(\omega\times(0, T))}+|\bar{y}-\bar{Y}|_{W^{2, 1}_2(Q)}
\leq C \delta^{1+\theta^*},
$$
where $C$ depends on $\kappa$, $c_0$,  $\alpha$, $\beta$, 
$n$, $T$, $\Omega$, $\omega$, $p$, $y_e$, $u_e$,  $a^{i j}$ and $f$, and its value may vary from line to line.
\end{theorem}

In Theorem \ref{th1}, we  show that   when the initial value $y_0$  and 
 the  targets $y_d, y_T$ in the cost functionals  and state constraints 
  all deviate slightly from $y_e$ 
  in suitable Sobolev spaces,  
 the gap between every optimal 
pair of ${\bf (\hat{P}_1)}$ and the unique optimal  pair of  ${\bf (\hat{P}_2)}$
is a higher-order  infinitesimal with respect to 
the deviations of  these given data.
  This fact  indicates that
the study of the optimal control problem with  terminal state constraints for (\ref{aeq11})
  can be replaced by that of an LQ problem for (\ref{aeq11L}), and that 
  the approximation error is of higher order in the size of the deviations.
  Note that requiring the deviation of $y_0$ from $y_e$, 
  as well as the error between $u$ and $u_e$, to be 
  small here is also to ensure 
 that the quasi-linear parabolic equation admits 
 a solution near $y_e$ over the entire time interval $[0, T]$.

When the optimal controls lie in the interior  of the  control set, the following 
second-order approximation result is derived as the second main result of this paper.
 \begin{theorem}\label{th2}
Fix $\kappa>0$ and $c_0\in (0, \kappa)$, and assume that   ${\bf(H)}$ holds. 
Then 
there exist  positive constants $\rho_*$ and $\delta_*$ such that for any  $\rho_1\leq \rho_*$ and  $\delta\leq \delta_*$, 
any optimal pair $(\bar{u}, \bar{y})$ of ${\bf (\hat{P}_1)}$ and the unique optimal pair 
$(\bar{v}, \bar{Y})$ of ${\bf (\hat{P}_2)}$ for which 
 $\bar{u}$ and $\bar{v}$ are interior points of $\mathcal{U}_{ad}$ satisfy 
$$
|\bar{u}-\bar{v}|_{L^p(\omega\times(0, T))}+|\bar{y}-\bar{Y}|_{W^{2, 1}_p(Q)}
\leq C \delta^{2}.
$$
\end{theorem}

Compared with  Theorem \ref{th1}, 
 the approximation order is improved to second order in the interior case. 
Furthermore, the approximation spaces for the optimal pairs  are  also 
improved  from $L^2(\omega\times(0, T))$ and $W^{2, 1}_2(Q)$
 to $L^p(\omega\times(0, T))$ and $W^{2, 1}_p(Q)$.

The rest of this paper is organized as follows. 
Section  \ref{Sect2} presents some preliminary results.  Section \ref{Sect3} 
 is devoted to  the proof of  Theorem \ref{th1}. 
 Finally, Section \ref{Sect4} is devoted to the proof of Theorem \ref{th2}.

\section{Preliminaries}\label{Sect2}

This section is devoted to establishing  the  local well-posedness of (\ref{aeq11}) near 
$y_e$, the quantitative approximation error between the two  models under 
 the same control and initial datum, 
and the existence of  optimal controls for ${\bf (\hat{P}_1)}$ and ${\bf (\hat{P}_2)}$.

First, we present the  local well-posedness result for (\ref{aeq11}). 
\begin{proposition}\label{Prop1}
There exists a positive constant  $\rho_2$  
such that for any  $y_0\in W^{2, p}(\Omega)\cap H^1_0(\Omega)$
 with
$|y_0-y_e|_{W^{2, p}(\Omega)}\leq \rho_2$ and any $u\in L^p(\omega\times(0, T))$ with 
$|u-u_e|_{L^p(\omega\times(0, T))}\leq \rho_2$, 
the quasi-linear parabolic equation $(\ref{aeq11})$
admits a unique strong solution $y\in W^{2,1}_p(Q)\cap C^{1, 0}(\overline{Q})$. Moreover, the following estimate holds:
\begin{equation}\label{App11}
|y-y_e|_{C^{1, 0}(\overline{Q})}+|y-y_e|_{W^{2,1}_p(Q)}\leq C_1(|u-u_e|_{L^p(\omega\times(0, T))}+|y_0-y_e|_{W^{2, p}(\Omega)}).
\end{equation}
\end{proposition}
\noindent{\bf Proof. }  The proof is divided into three steps.

\noindent{\bf Step 1. } First,  we define the operator $\mathcal{P}$ on $ W^{2, 1}_p(Q)$ by  
\begin{eqnarray*}
&&\mathcal{P}(y-y_e)=(y-y_e)_t-\sum\limits_{i, j=1}^n \big[a^{ij}(y_e, \nabla y_e)(y-y_e)_{x_i}\big]_{x_j}\\
&&\quad\quad\quad-\sum\limits_{i, j=1}^n\big[
a^{ij}_y(y_e, \nabla y_e)(y-y_e)y_{e, x_i}
\big]_{x_j}-\sum\limits_{i, j=1}^n\Big[
\sum\limits_{k=1}^n a^{ij}_{\zeta_k}(y_e, \nabla y_e)(y-y_e)_{x_k} y_{e, x_i}
\Big]_{x_j}\\
&&\quad\quad\quad+f_y(y_e, \nabla y_e)(y-y_e)+
\sum\limits_{k=1}^n f_{\zeta_k}(y_e, \nabla y_e)(y-y_e)_{x_k}, \ \ \forall\ y\in W^{2, 1}_p(Q).
\end{eqnarray*}
By (\ref{positive definite}), $\mathcal{P}$ is a uniformly parabolic operator. 
Set  
$$
\mathcal{K}=\Big\{\ \phi\in W^{2, 1}_p(Q)\ \Big|\ |\phi-y_e|_{W^{2,1}_p(Q)}\leq \varepsilon_*\ \Big\}, 
$$
where $\varepsilon_*\leq 1$ is a positive constant to be specified later. For any $\phi\in \mathcal{K}$, 
we define
\begin{eqnarray}\label{new0!}\left\{
\begin{array}{ll}
\displaystyle G(\phi)=f(\phi, \nabla\phi)-f(y_e, \nabla y_e)-f_y(y_e, \nabla y_e)(\phi-y_e)-\sum\limits_{k=1}^{n} f_{\zeta_k}(y_e, \nabla y_e)(\phi-y_e)_{x_k};&\\
\displaystyle F_1(\phi)=\sum\limits_{i, j=1}^n\Big\{
[a^{ij}(\phi, \nabla\phi)-a^{ij}(y_e, \nabla y_e)](\phi-y_e)_{x_i}\Big\}_{x_j};&\\
\displaystyle F_2(\phi)=\sum\limits_{i, j=1}^n\Big\{
[
a^{ij}(\phi, \nabla\phi)-a^{ij}(y_e, \nabla y_e)-a^{ij}_y(y_e, \nabla y_e)(\phi-y_e)&\\
\displaystyle \quad\quad\quad\quad\quad\quad\quad-
\sum\limits_{k=1}^{n} a^{ij}_{\zeta_k}(y_e, \nabla y_e)(\phi-y_e)_{x_k}
]y_{e, x_i}\Big\}_{x_j}.&
\end{array}\right.
\end{eqnarray}

Next,  for any $y_0\in W^{2, p}(\Omega)\cap H^1_0(\Omega)$
 and any $u\in L^p(\omega\times(0, T))$, 
  we define a mapping $\mathcal{L}$ on $\mathcal{K}$ as follows:  for each  $\phi\in \mathcal{K}$, 
let $y=\mathcal{L}(\phi)$ be the unique solution to the linear parabolic equation:
\begin{eqnarray}\label{new11}
	\left\{
	\begin{array}{ll}
		\mathcal{P}(y-y_e)=\chi_{\omega}(u-u_e)-G(\phi)+F_1(\phi)+F_2(\phi) &\mbox{ in }Q, \\ \ns
		y=0 &\mbox{ on }\Sigma, \\ \ns
		y(x, 0)=y_0(x) &\mbox{ in }\Omega.
	\end{array}
	\right.
\end{eqnarray}
It is straightforward to verify that any fixed point of the mapping $\mathcal{L}$ is a strong solution to 
(\ref{aeq11}). 
In the following,  we prove that $\mathcal{L}$  has a unique fixed point  on $\mathcal{K}$
via  the Banach contraction mapping principle. 

\noindent{\bf Step 2. } In this step, we prove that $\mathcal{L}(\mathcal{K})\subseteq \mathcal{K}$. 
To this end, we first establish 
 the  estimates for 
$G$, $F_1$ and $F_2$ in $L^p(Q)$.

Since $f\in C^2(\mathbb{R}^{1+n})$ and 
$|\phi-y_e|_{C^{1, 0}(\overline{Q})}\leq 
C_1|\phi-y_e|_{W^{2,1}_p(Q)}\leq C_1\varepsilon_*$,  
it follows from Taylor's expansion that 
\begin{equation}\label{new12}
|G(\phi)|_{L^p(Q)}\leq C_1|\phi-y_e|_{C^{1, 0}(\overline{Q})}
|\phi-y_e|_{W^{1, 0}_p(Q)}\leq C_1|\phi-y_e|^2_{W^{2, 1}_p(Q)}.
\end{equation}

Next,  noting that  $a^{ij}\in C^2(\mathbb{R}^{1+n})$, we estimate $F_1(\phi)$ as follows:   
\begin{eqnarray*}
&&|F_1(\phi)|_{L^p(Q)}\leq C_1\sum\limits_{i,j=1}^n|[a^{ij}(\phi, \nabla\phi)-
a^{ij}(y_e, \nabla y_e)](\phi-y_e)_{x_i x_j}|_{L^p(Q)}\\[-3mm]
&&\quad\quad\quad\quad\quad\quad\quad\quad+C_1\sum\limits_{i,j=1}^n|[a^{ij}(\phi, \nabla\phi)-
a^{ij}(y_e, \nabla y_e)]_{x_j}(\phi-y_e)_{x_i}|_{L^p(Q)}\\[-3mm]
&&\leq C_1|\phi-y_e|_{C^{1, 0}(\overline{Q})}
|\phi-y_e|_{W^{2, 1}_p(Q)}+
C_1\sum\limits_{i,j=1}^n |
[a^{ij}_y(\phi, \nabla\phi)\phi_{x_j}-
a^{ij}_y(y_e, \nabla y_e)y_{e, x_j}](\phi-y_e)_{x_i}
|_{L^p(Q)}\\[-3mm]
&&\quad +
C_1\sum\limits_{i,j,k=1}^n |
[a^{ij}_{\zeta_k}(\phi, \nabla\phi)\phi_{x_k x_j}-
a^{ij}_{\zeta_k}(y_e, \nabla y_e)y_{e, x_kx_j}](\phi-y_e)_{x_i}
|_{L^p(Q)}.
\end{eqnarray*}
For the second term on the right-hand side, we have
\begin{eqnarray*}
&&|[a^{ij}_y(\phi, \nabla\phi)\phi_{x_j}-
a^{ij}_y(y_e, \nabla y_e)y_{e, x_j}](\phi-y_e)_{x_i}|_{L^p(Q)}\\[2mm]
&&\leq C_1|
a^{ij}_y(\phi, \nabla\phi)(\phi_{x_j}-y_{e, x_j})(\phi-y_e)_{x_i}
|_{L^p(Q)}+C_1|
[a^{ij}_y(\phi, \nabla\phi)-a^{ij}_y(y_e, \nabla y_e)]
y_{e, x_j}(\phi-y_e)_{x_i}
|_{L^p(Q)}\\[2mm]
&&\leq C_1(1+|y_e|_{C^1(\overline{\Omega})})|\phi-y_e|_{C^{1, 0}(\overline{Q})}|\phi-y_e|_{W^{1, 0}_p(Q)}
\leq C_1|\phi-y_e|^2_{W^{2, 1}_p(Q)}.
\end{eqnarray*}
Furthermore, for the third term, we obtain  
\begin{eqnarray}\label{qq1}
\begin{array}{ll}
&|[a^{ij}_{\zeta_k}(\phi, \nabla\phi)\phi_{x_kx_j}-
a^{ij}_{\zeta_k}(y_e, \nabla y_e)y_{e, x_k x_j}](\phi-y_e)_{x_i}|_{L^p(Q)}\\[2mm]
&\leq C_1|[a^{ij}_{\zeta_k}(\phi, \nabla\phi)\!-\!
a^{ij}_{\zeta_k}(y_e, \nabla y_e)]\phi_{x_k x_j} (\phi-y_e)_{x_i}|_{L^p(Q)}\\[2mm]
&\quad+C_1|
a^{ij}_{\zeta_k}(y_e, \nabla y_e)(\phi\!-\!y_e)_{x_k x_j} (\phi-y_e)_{x_i}|_{L^p(Q)}\\[2mm]
&\leq C_1|\phi-y_e|^2_{C^{1, 0}(\overline{Q})}|\phi|_{W^{2, 1}_p(Q)}
+C_1|\phi-y_e|_{C^{1, 0}(\overline{Q})}|\phi-y_e|_{W^{2, 1}_p(Q)}
\leq C_1|\phi-y_e|_{W^{2, 1}_p(Q)}^2.
\end{array}
\end{eqnarray}
Consequently, we arrive at the estimate
\begin{equation}\label{new13}
|F_1(\phi)|_{L^p(Q)}\leq C_1|\phi-y_e|_{W^{2, 1}_p(Q)}^2.
\end{equation}

Now, we estimate $F_2(\phi)$. By definition,  
\begin{eqnarray*}
\begin{array}{ll}
&\displaystyle
F_2(\phi)=\sum\limits_{i, j=1}^n
\Big[a^{ij}(\phi, \nabla\phi)\!-\!a^{ij}(y_e, \nabla y_e)\!-\!a^{ij}_y(y_e, \nabla y_e)(\phi-y_e)
\!-\!
\sum\limits_{k=1}^{n} a^{ij}_{\zeta_k}(y_e, \nabla y_e)(\phi-y_e)_{x_k}
\Big]y_{e, x_i x_j}\\
&\displaystyle\quad+\!
\sum\limits_{i, j=1}^n
\Big[a^{ij}(\phi, \nabla\phi)\!-\!a^{ij}(y_e, \nabla y_e)\!-\!a^{ij}_y(y_e, \nabla y_e)(\phi-y_e)
\!-\!
\sum\limits_{k=1}^{n} a^{ij}_{\zeta_k}(y_e, \nabla y_e)(\phi-y_e)_{x_k}
\Big]_{x_j}y_{e, x_i}.
\end{array}
\end{eqnarray*}
For the first term on the right-hand side, we have
\begin{eqnarray}\label{qq2}
\begin{array}{rl}
&\displaystyle\Big|\Big[a^{ij}(\phi, \nabla\phi)\!-\!a^{ij}(y_e, \nabla y_e)\!-\!a^{ij}_y(y_e, \nabla y_e)(\phi-y_e)
\!-\!
\sum\limits_{k=1}^{n} a^{ij}_{\zeta_k}(y_e, \nabla y_e)(\phi-y_e)_{x_k}
\Big]y_{e, x_i x_j}\Big|_{L^p(Q)}\\
&\displaystyle\leq 
C_1|\phi-y_e|^2_{C^{1, 0}(\overline{Q})}|y_e|_{W^{2, p}(\Omega)}\leq 
C_1|\phi-y_e|_{W^{2, 1}_p(Q)}^2.
\end{array}
\end{eqnarray}
Furthermore, for the second term, we notice that the bracketed expression can be rewritten as
\begin{eqnarray*}
&&\Big[a^{ij}(\phi, \nabla\phi)\!-\!a^{ij}(y_e, \nabla y_e)\!-\!a^{ij}_y(y_e, \nabla y_e)(\phi-y_e)
\!-\!
\sum\limits_{k=1}^{n} a^{ij}_{\zeta_k}(y_e, \nabla y_e)(\phi-y_e)_{x_k}
\Big]_{x_j}\\[-3mm]
&&=[a^{ij}_y(\phi, \nabla\phi)-a^{ij}_y(y_e, \nabla y_e)](\phi-y_e)_{x_j}
+\sum\limits_{k=1}^{n}[a^{ij}_{\zeta_k}(\phi, \nabla\phi)
-a^{ij}_{\zeta_k}(y_e, \nabla y_e)](\phi-y_e)_{x_k x_j}\\[-3mm]
&&\quad+
\Big[
a^{ij}_y(\phi, \nabla\phi)\!-\!a^{ij}_y(y_e, \nabla y_e)\!-\!a^{ij}_{yy}(y_e, \nabla y_e)(\phi-y_e)
\!-\!
\sum\limits_{k=1}^{n} a^{ij}_{y\zeta_k}(y_e, \nabla y_e)(\phi-y_e)_{x_k}
\Big]y_{e, x_j}\\[-3mm]
&&\quad+\sum\limits_{k=1}^{n}
\Big[
a^{ij}_{\zeta_k}(\phi, \nabla\phi)\!-\!a^{ij}_{\zeta_k}(y_e, \nabla y_e)\!-\!a^{ij}_{\zeta_k y}
(y_e, \nabla y_e)(\phi-y_e)
\!-\!
\sum\limits_{\ell=1}^{n} a^{ij}_{\zeta_k \zeta_{\ell}}(y_e, \nabla y_e)(\phi-y_e)_{x_\ell}
\Big]y_{e, x_k x_j}\\
&&=I_1+I_2+I_3,
\end{eqnarray*}
where $I_i$ $(i=1, 2, 3)$ denotes the respective group of terms on the right-hand side. 
Since $a^{ij}\in C^3(\mathbb{R}^{1+n})$,  
 it follows from Taylor's expansion that 
\begin{eqnarray*}
&&|I_1|_{L^p(Q)}+|I_2|_{L^p(Q)}\leq 
C_1|\phi-y_e|_{C^{1, 0}(\overline{Q})}|\phi-y_e|_{W^{2, 1}_p(Q)}
\leq C_1|\phi-y_e|_{W^{2, 1}_p(Q)}^2;\\
&&|I_3|_{L^p(Q)}\leq  C_1|\phi-y_e|^2_{C^{1, 0}(\overline{Q})}|y_e|_{W^{2, p}(\Omega)}\leq C_1|\phi-y_e|_{W^{2, 1}_p(Q)}^2.
\end{eqnarray*}
Hence, we obtain 
\begin{equation}\label{new14}
|F_2(\phi)|_{L^p(Q)}\leq C_1|\phi-y_e|_{W^{2, 1}_p(Q)}^2.
\end{equation}

By virtue of the $L^p$ estimates for the linear parabolic equation (\ref{new11}) (see \cite{Lady}), 
and (\ref{new12})--(\ref{new14}),  we deduce that 
\begin{eqnarray}\label{LI}
\begin{array}{rl}
&\displaystyle|\mathcal{L}(\phi)-y_e|_{W^{2, 1}_p(Q)}=|y-y_e|_{W^{2, 1}_p(Q)}\\
&\displaystyle\leq C_1\big(|u-u_e|_{L^p(\omega\times(0, T))}+|y_0-y_e|_{W^{2, p}(\Omega)}+
|\phi-y_e|^2_{W^{2, 1}_p(Q)}\big)\\
&\displaystyle\leq C_1\big(|u-u_e|_{L^p(\omega\times(0, T))}+|y_0-y_e|_{W^{2, p}(\Omega)}\big)
+C_1\varepsilon_*^2\leq C_1(\rho_2+\varepsilon^2_*).
\end{array}
\end{eqnarray}
We choose  $\varepsilon_*$ and $\rho_2$ sufficiently small such that $C_1(\rho_2+\varepsilon_*^2)\leq \varepsilon_*$, and therefore, 
$$|\mathcal{L}(\phi)-y_e|_{W^{2, 1}_p(Q)}\leq  \varepsilon_*.$$  This means that 
$\mathcal{L}(\mathcal{K})\subseteq \mathcal{K}$. 

\medskip

\noindent{\bf Step 3. } In this step, we prove that $\mathcal{L}$ is a contraction mapping  on $\mathcal{K}$.

Denote by $y_i$ $(i=1, 2)$ the solutions to (\ref{new11}) corresponding to  $\phi_i\in \mathcal{K}$. Then, 
\begin{equation}\label{new15}
|y_1-y_2|_{W^{2, 1}_p(Q)}\leq C_1\Big[|G(\phi_1)-G(\phi_2)|_{L^p(Q)}
+|F_1(\phi_1)-F_1(\phi_2)|_{L^p(Q)}+|F_2(\phi_1)-F_2(\phi_2)|_{L^p(Q)}\Big].
\end{equation}

For the first term on the right-hand side,  by Taylor's expansion,
\begin{eqnarray}\label{new16}
\begin{array}{rl}
&\displaystyle 
|G(\phi_1)-G(\phi_2)|_{L^p(Q)}=
\Big|
f(\phi_1, \nabla\phi_1)-f(\phi_2, \nabla\phi_2)\\
&\displaystyle\quad\quad\quad\quad\quad\quad\quad\quad\quad\quad\quad
-f_y(y_e, \nabla y_e)(\phi_1-\phi_2)
-\sum\limits_{k=1}^{n} f_{\zeta_k}(y_e, \nabla y_e)(\phi_1-\phi_2)_{x_k}
\Big|_{L^p(Q)}\\
&\displaystyle \leq C_1\Big|
\Big[\int^1_0 f_y(\phi_2+s(\phi_1-\phi_2),  \nabla\phi_2+s\nabla(\phi_1-\phi_2))ds-f_y(y_e, \nabla y_e)\Big](\phi_1-\phi_2)
\Big|_{L^p(Q)}\\
&\displaystyle \quad+C_1\Big|
\sum\limits_{k=1}^{n}\Big[
\int^1_0 f_{\zeta_k}(\phi_2\!+\!s(\phi_1\!-\!\phi_2),  \nabla\phi_2\!+\!s\nabla(\phi_1\!-\!\phi_2))ds\!-\!f_{\zeta_k}(y_e, \nabla y_e)\Big](\phi_1\!-\!\phi_2)_{x_k}
\Big|_{L^p(Q)}\\
&\displaystyle\leq C_1\Big(|\phi_1-y_e|_{C^{1, 0}(\overline{Q})}+|\phi_2-y_e|_{C^{1, 0}(\overline{Q})}\Big)
|\phi_1-\phi_2|_{W^{2, 1}_p(Q)}\leq C_1\varepsilon_*|\phi_1-\phi_2|_{W^{2, 1}_p(Q)}.
\end{array}
\end{eqnarray}
Further,  we write 
$$\displaystyle F_1(\phi_1)-F_1(\phi_2)=\sum\limits_{i, j=1}^n (\hat{I}_1^{ij}+\hat{I}_2^{ij}),
$$
where 
\begin{eqnarray*}
&&\hat{I}_1^{ij}=\big[
a^{ij}(\phi_1, \nabla\phi_1)-a^{ij}(\phi_2, \nabla\phi_2)
\big](\phi_1-y_e)_{x_i x_j}+
\big[
a^{ij}(\phi_2, \nabla\phi_2)-a^{ij}(y_e, \nabla y_e)
\big](\phi_1-\phi_2)_{x_i x_j};\\[2mm]
&&\hat{I}_2^{ij}=\big[
a^{ij}(\phi_1, \nabla\phi_1)-a^{ij}(\phi_2, \nabla\phi_2)
\big]_{x_j}(\phi_1-y_e)_{x_i}+
\big[
a^{ij}(\phi_2, \nabla\phi_2)-a^{ij}(y_e, \nabla y_e)
\big]_{x_j}(\phi_1-\phi_2)_{x_i}. 
\end{eqnarray*}
By virtue of Taylor's expansion, we estimate the first part as 
\begin{eqnarray*}
\begin{array}{rl}
&\displaystyle\sum\limits_{i,j=1}^{n} |\hat{I}_1^{ij}|_{L^p(Q)}
\leq C_1|\phi_1-y_e|_{W^{2, 1}_p(Q)}|\phi_1-\phi_2|_{C^{1, 0}(\overline{Q})}
+C_1|\phi_2-y_e|_{C^{1, 0}(\overline{Q})}|\phi_1-\phi_2|_{W^{2, 1}_p(Q)}\\
&\displaystyle\leq C_1\varepsilon_*|\phi_1-\phi_2|_{W^{2, 1}_p(Q)}.
\end{array}
\end{eqnarray*}
For $\hat{I}_2^{ij}$, expanding the derivatives yields
\begin{eqnarray*}
&&\hat{I}_2^{ij}=\Big[
a^{ij}_y(\phi_1, \nabla \phi_1)\phi_{1, x_j}-a^{ij}_y(\phi_2, \nabla \phi_2)\phi_{2, x_j}\\
&&\quad\quad\quad+
\sum\limits_{k=1}^{n} a^{ij}_{\zeta_k}(\phi_1, \nabla \phi_1)\phi_{1, x_k x_j}-
\sum\limits_{k=1}^{n} a^{ij}_{\zeta_k}(\phi_2, \nabla \phi_2)\phi_{2, x_k x_j}
\Big](\phi_1-y_e)_{x_i} \\
&&\quad\quad\quad+\Big[
a^{ij}_y(\phi_2, \nabla \phi_2)\phi_{2, x_j}-a^{ij}_y(y_e, \nabla y_e)y_{e, x_j}\\
&&\quad\quad\quad+
\sum\limits_{k=1}^{n} a^{ij}_{\zeta_k}(\phi_2, \nabla \phi_2)\phi_{2, x_k x_j}-
\sum\limits_{k=1}^{n} a^{ij}_{\zeta_k}(y_e, \nabla y_e)y_{e, x_k x_j}
\Big](\phi_1-\phi_2)_{x_i}.
\end{eqnarray*}
It is straightforward to verify that
\begin{eqnarray*}
\begin{array}{rl}
&\displaystyle\sum\limits_{i,j=1}^{n} |\hat{I}_2^{ij}|_{L^p(Q)}
\leq C_1\varepsilon_* (|\phi_1-\phi_2|_{C^{1, 0}(\overline{Q})}+|\phi_1-\phi_2|_{W^{2, 1}_p(Q)})\\
&\displaystyle\quad\quad\quad\quad\quad\quad\quad\quad
+C_1|\phi_1-\phi_2|_{C^{1, 0}(\overline{Q})}(|\phi_2-y_e|_{C^{1, 0}(\overline{Q})}+|\phi_2-y_e|_{W^{2, 1}_p(Q)})\\
&\displaystyle\leq C_1\varepsilon_*|\phi_1-\phi_2|_{W^{2, 1}_p(Q)}.
\end{array}
\end{eqnarray*}
Consequently, we obtain 
\begin{equation}\label{new17}
|F_1(\phi_1)-F_1(\phi_2)|_{L^p(Q)}\leq C_1\varepsilon_*|\phi_1-\phi_2|_{W^{2, 1}_p(Q)}.
\end{equation}

Furthermore, by definition, 
$$
\displaystyle F_2(\phi_1)-F_2(\phi_2)=\sum\limits_{i, j=1}^n (\tilde{I}_1^{ij}+\tilde{I}_2^{ij}),
$$
where 
\begin{eqnarray*}
\begin{array}{rl}
&\displaystyle\tilde{I}_1^{ij}=\Big[
a^{ij}(\phi_1, \nabla\phi_1)\!-\!a^{ij}(\phi_2, \nabla\phi_2)
\!-\!a^{ij}_y(y_e, \nabla y_e)(\phi_1-\phi_2)
\!-\!\sum\limits_{k=1}^{n} a^{ij}_{\zeta_k}(y_e, \nabla y_e)(\phi_1-\phi_2)_{x_k}
\Big]y_{e, x_i x_j}; \\
&\displaystyle\tilde{I}_2^{ij}=\Big[
a^{ij}(\phi_1, \nabla\phi_1)\!-\!a^{ij}(\phi_2, \nabla\phi_2)
\!-\!a^{ij}_y(y_e, \nabla y_e)(\phi_1-\phi_2)
\!-\!\sum\limits_{k=1}^{n} a^{ij}_{\zeta_k}(y_e, \nabla y_e)(\phi_1-\phi_2)_{x_k}
\Big]_{x_j}y_{e, x_i}.
\end{array} 
\end{eqnarray*}
Notice that
\begin{eqnarray*}
&&\tilde{I}_1^{ij}=\Big\{\Big[
\int^1_0 a^{ij}_y(\phi_2+s(\phi_1-\phi_2), \nabla\phi_2+s\nabla(\phi_1-\phi_2))ds
-a^{ij}_y(y_e, \nabla y_e)\Big](\phi_1-\phi_2)\\
&&\quad+\sum\limits_{k=1}^{n}
\Big[\int^1_0 a^{ij}_{\zeta_k}(\phi_2+s(\phi_1-\phi_2), \nabla\phi_2+s\nabla(\phi_1-\phi_2))ds
-a^{ij}_{\zeta_k}(y_e, \nabla y_e)\Big](\phi_1-\phi_2)_{x_k}\Big\} y_{e, x_i x_j}.
\end{eqnarray*}
Hence, 
$$
\sum\limits_{i,j=1}^{n}|\tilde{I}_1^{ij}|_{L^p(Q)}
\leq 
C_1(|\phi_1-y_e|_{C^{1, 0}(\overline{Q})}+|\phi_2-y_e|_{C^{1, 0}(\overline{Q})})
|\phi_1-\phi_2|_{C^{1, 0}(\overline{Q})}\leq C_1\varepsilon_*|\phi_1-\phi_2|_{W^{2, 1}_p(Q)}.
$$

By definition, 
$\tilde{I}_2^{ij}$ can be decomposed into the following sum: 
$$
\displaystyle \tilde{I}_2^{ij}=\sum\limits_{k=1}^{n} (L_1^k+L_2^k) y_{e, x_i}
+(L_3+L_4)y_{e, x_i},
$$
where 
\begin{eqnarray*}
&&L_1^k=a^{ij}_{\zeta_k}(\phi_1, \nabla\phi_1)(\phi_1-y_e)_{x_k x_j}
-a^{ij}_{\zeta_k}(\phi_2, \nabla\phi_2)(\phi_2-y_e)_{x_k x_j}
-a^{ij}_{\zeta_k}(y_e, \nabla y_e)(\phi_1-\phi_2)_{x_k x_j};\\
&&L_2^k=\Big[
a^{ij}_{\zeta_k}(\phi_1, \nabla\phi_1)-a^{ij}_{\zeta_k}(\phi_2, \nabla\phi_2)
-a^{ij}_{\zeta_k y}(y_e, \nabla y_e)(\phi_1-\phi_2)\\
&&\quad\quad\quad\quad-\sum\limits_{\ell=1}^{n} a^{ij}_{\zeta_k \zeta_{\ell}}(y_e, \nabla y_e)
(\phi_1-\phi_2)_{x_\ell}\Big]y_{e, x_k x_j};\\
&&L_3=a^{ij}_{y}(\phi_1, \nabla\phi_1)(\phi_1-y_e)_{x_j}
-a^{ij}_{y}(\phi_2, \nabla\phi_2)(\phi_2-y_e)_{x_j}
-a^{ij}_{y}(y_e, \nabla y_e)(\phi_1-\phi_2)_{x_j};\\
&&L_4=\Big[
a^{ij}_{y}(\phi_1, \nabla\phi_1)\!-\!a^{ij}_{y}(\phi_2, \nabla\phi_2)
\!-\!a^{ij}_{yy}(y_e, \nabla y_e)(\phi_1\!-\!\phi_2)
\!-\!\sum\limits_{k=1}^{n} a^{ij}_{\zeta_k y}(y_e, \nabla y_e)(\phi_1\!-\!\phi_2)_{x_k}
\Big]y_{e, x_j}.
\end{eqnarray*}

Now, we estimate the  terms above. Notice that $L_1^k$ can be rewritten as 
\begin{eqnarray*}
&&L_1^k=[a^{ij}_{\zeta_k}(\phi_1, \nabla\phi_1)-a^{ij}_{\zeta_k}(\phi_2, \nabla\phi_2)]
(\phi_1-y_e)_{x_k x_j}+[a^{ij}_{\zeta_k}(\phi_2, \nabla\phi_2)-a^{ij}_{\zeta_k}(y_e, \nabla y_e)](\phi_1-\phi_2)_{x_k x_j}.
\end{eqnarray*}
Hence, 
\begin{eqnarray*}
&&\sum\limits_{k=1}^{n} |L_1^k|_{L^p(Q)}\leq C_1|\phi_1-\phi_2|_{C^{1, 0}(\overline{Q})} |\phi_1-y_e|_{W^{2, 1}_{p}(Q)}
+C_1|\phi_2-y_e|_{C^{1, 0}(\overline{Q})} |\phi_1-\phi_2|_{W^{2, 1}_{p}(Q)}\\
&&\leq C_1\varepsilon_* |\phi_1-\phi_2|_{W^{2, 1}_{p}(Q)}.
\end{eqnarray*}
Further, 
\begin{eqnarray*}
&&L_2^k=\Big[\int^1_0 a^{ij}_{\zeta_k y}(\phi_2+s(\phi_1-\phi_2), 
\nabla\phi_2+s\nabla(\phi_1-\phi_2))ds-a^{ij}_{\zeta_k y}(y_e, \nabla y_e)\Big]
(\phi_1-\phi_2)y_{e, x_j x_k}\\
&&\quad+\sum\limits_{\ell=1}^{n}
\Big[\int^1_0 a^{ij}_{\zeta_k \zeta_{\ell}}(\phi_2+s(\phi_1-\phi_2), 
\nabla\phi_2+s\nabla(\phi_1-\phi_2))ds-a^{ij}_{\zeta_k \zeta_{\ell}}(y_e, \nabla y_e)\Big]
(\phi_1-\phi_2)_{x_\ell}y_{e, x_j x_k}.
\end{eqnarray*}
Consequently,
\begin{eqnarray*}
&&\sum\limits_{k=1}^{n} |L_2^k|_{L^p(Q)}
\leq C_1|\phi_1-\phi_2|_{C^{1, 0}(\overline{Q})}(
|\phi_1-y_e|_{C^{1, 0}(\overline{Q})}
+C_1|\phi_2-y_e|_{C^{1, 0}(\overline{Q})})
\leq C_1\varepsilon_* |\phi_1-\phi_2|_{W^{2, 1}_{p}(Q)}.
\end{eqnarray*}
Similarly,  we  obtain 
\begin{eqnarray*}
&& |L_3|_{L^p(Q)}+|L_4|_{L^p(Q)}
\leq C_1\varepsilon_* |\phi_1-\phi_2|_{W^{2, 1}_{p}(Q)}.
\end{eqnarray*}
Combining these bounds yields
$$
\sum\limits_{i,j=1}^{n}|\tilde{I}_2^{ij}|_{L^p(Q)}
\leq 
C_1\varepsilon_*|\phi_1-\phi_2|_{W^{2, 1}_p(Q)}, 
$$
which implies that
\begin{equation}\label{new18}
|F_2(\phi_1)-F_2(\phi_2)|_{L^p(Q)}\leq C_1\varepsilon_*|\phi_1-\phi_2|_{W^{2, 1}_p(Q)}.
\end{equation}

Substituting (\ref{new16})--(\ref{new18}) into (\ref{new15}), we have 
$$|y_1-y_2|_{W^{2, 1}_p(Q)}\leq C_1\varepsilon_*|\phi_1-\phi_2|_{W^{2, 1}_p(Q)}.
$$
We choose $\varepsilon_*$ sufficiently small such that 
$C_1\varepsilon_*<1$. Therefore, $\mathcal{L}$ is a  contraction mapping  on $\mathcal{K}$, 
and it admits a unique fixed point.  The uniqueness of solutions  follows from the classical energy method.
Finally, by (\ref{LI}), 
\begin{equation}\label{new00}
|y-y_e|_{W^{2, 1}_p(Q)}
\leq C_1\big(|u-u_e|_{L^p(\omega\times(0, T))}+|y_0-y_e|_{W^{2, p}(\Omega)}\big)+C_1\varepsilon_* |y-y_e|_{W^{2, 1}_p(Q)}.
\end{equation}
When $\varepsilon_*$ is sufficiently small, 
the desired estimate (\ref{App11}) follows directly  from (\ref{new00}).  
 \endpf

\medskip

Next, we establish the approximation result between (\ref{aeq11}) and (\ref{aeq11L}) with identical 
initial data and controls. 
\begin{proposition}\label{Prop2}
For the positive constant  $\rho_2$ given in Proposition $\ref{Prop1}$,   
  let  $y_0\in W^{2, p}(\Omega)\cap H^1_0(\Omega)$
 with
$|y_0-y_e|_{W^{2, p}(\Omega)}\leq \rho_2$ and $u\in L^p(\omega\times(0, T))$ with 
$|u-u_e|_{L^p(\omega\times(0, T))}\leq \rho_2$. Then the solutions $y(\cdot, \cdot; u)$ to $(\ref{aeq11})$ and $Y(\cdot, \cdot; u)$ to $(\ref{aeq11L})$ 
corresponding to  the same control $u=v$ satisfy the  approximation estimate: 
\begin{equation}\label{App22}
|y(\cdot, \cdot; u)-Y(\cdot, \cdot; u)|_{W^{2,1}_p(Q)}\leq C_1(|u-u_e|^2_{L^p(\omega\times(0, T))}+
|y_0-y_e|^2_{W^{2, p}(\Omega)}).
\end{equation}
\end{proposition}
\noindent{\bf Proof. }  First, by virtue of Proposition \ref{Prop1}, 
 for any  $y_0\in W^{2, p}(\Omega)\cap H^1_0(\Omega)$
  and  $u\in L^p(\omega\times(0, T))$ satisfying the smallness condition bounded by $\rho_2$, 
the quasi-linear parabolic equation $(\ref{aeq11})$
admits a unique strong solution $y\in W^{2,1}_p(Q)\cap C^{1, 0}(\overline{Q})$. 
Furthermore, by subtracting  the approximate equation (\ref{aeq11L}) from (\ref{aeq11}),  
the difference $y(\cdot, \cdot; u)-Y(\cdot, \cdot; u)$ satisfies the parabolic  equation:
\begin{eqnarray}\label{sec33}
	\left\{
	\begin{array}{ll}
		\mathcal{P}(y-Y)=-G(y)+F_1(y)+F_2(y) &\mbox{ in }Q, \\ \ns
		y-Y=0 &\mbox{ on }\Sigma, \\ \ns
		(y-Y)(x, 0)=0 &\mbox{ in }\Omega,
	\end{array}
	\right.
\end{eqnarray}
where  $G$, $F_1$ and $F_2$ are defined analogously to those in  (\ref{new0!}) 
 (evaluated at $y$ in place of $\phi$).

By virtue of the $L^p$ estimates for linear parabolic equations, 
and the estimates (\ref{new12})--(\ref{new14}), we deduce that 
$$
|y-Y|_{W^{2,1}_p(Q)}\leq C_1\Big(|G(y)|_{L^p(Q)}+|F_1(y)|_{L^p(Q)}
+|F_2(y)|_{L^p(Q)}\Big)\leq C_1|y-y_e|^2_{W^{2,1}_p(Q)}.
$$
Combining this inequality with (\ref{App11}) yields the desired estimate (\ref{App22}). \endpf

\medskip

Finally,   we establish the existence results for the  optimal controls.
\begin{proposition}\label{prop1}
Under the assumption ${\bf(H)}$, for a sufficiently small $\delta$,  the following assertions hold:

$(1)$ There exists at least one optimal control  for the optimal control problem ${\bf (\hat{P}_1)}$;

$(2)$ There exists a unique  optimal control  for the optimal control problem ${\bf (\hat{P}_2)}$.
\end{proposition}
\noindent{\bf Proof. }  The proof is similar to that of the existence of  optimal controls for ${\bf (P_1)}$ 
and ${\bf (P_2)}$   in \cite{LWZ} via the minimizing sequence method. 
The key step is to prove that $\mathcal{U}^1_{ad}\neq\emptyset$ and $\mathcal{U}^2_{ad}\neq\emptyset$.
Indeed,  by the assumption ${\bf(H)}$, $\mathcal{U}^2_{ad}\neq\emptyset$. 
Further, by Proposition \ref{Prop2},  for a sufficiently small $\delta>0$, 
\begin{eqnarray*}
&&|y(\cdot, T; u_e)-y_T|_{L^2(\Omega)}\leq 
|Y(\cdot, T; u_e)-y_T|_{L^2(\Omega)}+|y(\cdot, T; u_e)-Y(\cdot, T; u_e)|_{L^2(\Omega)}\\
&&\leq (\kappa-c_0)\delta+C|y_0-y_e|^2_{W^{2, p}(\Omega)}
\leq (\kappa-c_0)\delta+C\delta^2\leq \kappa\delta.
\end{eqnarray*}
This indicates that $\mathcal{U}^1_{ad}\neq\emptyset$, 
and $u_e\in \mathcal{U}^1_{ad}\cap \mathcal{U}^2_{ad}$.\endpf

\section{Proof of Theorem \ref{th1}}\label{Sect3}

 In this section, we shall give a proof of Theorem \ref{th1}. 
 First,  recall 
  the magnitude of the deviations of the given data from the stationary solution as
$$\delta=|y_0-y_e|_{W^{2, p}(\Omega)}+|y_T-y_e|_{L^p(\Omega)}+
|y_d-y_e|_{L^p(Q)}.$$ 
If $\delta=0$, then $\bar{u}=\bar{v}=u_e$ and $\bar{y}=\bar{Y}=y_e$.  Henceforth, we assume that $\delta>0$.

For any  given $L>0$, we define
$$
\mathcal{U}^{L}_{\delta}=
\Big\{\ u\in\mathcal{U}_{ad}\ \Big|\ |u-u_e|_{L^2(\omega\times(0, T))}\leq L\delta\  \Big\}, 
$$
and  
$$
\displaystyle \theta_{r}\triangleq\frac{1/r-1/p}{1/2-1/p}>0 \quad\quad \forall \ 
r\in (n+2, p).
$$

Then, we have the following quantitative estimates for controls in the set $
\mathcal{U}^{L}_{\delta}$.
\begin{proposition}\label{prop2}
For sufficiently small  $\rho_2$ with $\rho_1\leq\rho_2$, 
   any $L>0$  and $r\in (n+2, p)$, 
   there exists  a positive constant $C_L$, which depends on $L$, $\alpha$, $\beta$, $n$, $T$, $\Omega$, $\omega$, $p$, 
   $r$, $y_e$, $u_e$,  $a^{i j}$ and $f$, but is independent of $\delta$, such that 
 for any $u\in \mathcal{U}^{L}_{\delta}$, it holds that
 \begin{equation}\label{sec6}
 |y(\cdot, \cdot; u)-y_e(\cdot)|_{W^{2, 1}_2(Q)}+ |Y(\cdot, \cdot; u)-y_e(\cdot)|_{W^{2, 1}_2(Q)}\leq C_L \delta,
 \end{equation}
  \begin{equation}\label{sec7}
 % |y(\cdot, \cdot; u)-y_e|_{C^{1, 0}(\overline{Q})}\!\leq\! C_L \delta^{\theta_r}\ \mbox{ and }\ 
 |y(\cdot, \cdot; u)-y_e(\cdot)|_{W^{2, 1}_r(Q)}\leq C_L \delta^{\theta_r}\quad\mbox{and}\quad
 |y(\cdot, \cdot; u)\!-\!Y(\cdot, \cdot; u)|_{W^{2, 1}_2(Q)}\!\leq\! C_L \delta^{1+\theta_r}.
 \end{equation}
\end{proposition}
\noindent{\bf Proof. } First,  recall that $y=y(\cdot, \cdot; u)$ solves
\begin{eqnarray*}
	\left\{
	\begin{array}{ll}
		\mathcal{P}(y-y_e)=\chi_{\omega}(u-u_e)-G(y)+F_1(y)+F_2(y) &\mbox{ in }Q, \\ \ns
		y=0 &\mbox{ on }\Sigma, \\ \ns
		y(x, 0)=y_0(x) &\mbox{ in }\Omega.
	\end{array}
	\right.
\end{eqnarray*}
For any $q\in [2, p)$,  define $\theta_{q}\triangleq (\frac{1}{q}-\frac{1}{p})/(\frac{1}{2}-\frac{1}{p})$. By the interpolation inequality, for any $u\in \mathcal{U}^{L}_{\delta}$,  we have 
\begin{equation}\label{sec8}
|u-u_e|_{L^q(\omega\times(0, T))}\leq 
|u-u_e|_{L^2(\omega\times(0, T))}^{\theta_q} |u-u_e|_{L^p(\omega\times(0, T))}^{1-\theta_q} 
\leq (L\delta)^{\theta_q} \rho_1^{1-\theta_q} \leq C_L \delta^{\theta_q}.
\end{equation}

Examining  the proofs  of  the estimates (\ref{new12}), (\ref{new13}) and (\ref{new14}) 
shows that  all remaining  terms in $|G(y)|_{L^q(Q)}$,  $|F_1(y)|_{L^q(Q)}$ and $|F_2(y)|_{L^q(Q)}$
can be bounded  by $C|y-y_e|_{W^{2,1}_q(Q)}|y-y_e|_{C^{1, 0}(\overline{Q})}$, except for 
the $L^q$-norms associated with (\ref{qq1}), (\ref{qq2}) and $I_3$. 
 We re-estimate  these  terms below.
Note that for $p>n+2$,    setting $s=pq/(p-q)$ gives 
$$
|f_1 g_1|_{L^q(Q)}\leq |f_1|_{L^s(Q)}|g_1|_{L^p(Q)}\ 
\forall\  f_1\in L^s(Q), \  g_1\in L^p(Q);
$$
and 
$$
|h_1|_{W^{1, 0}_s(Q)}\leq C|h_1|_{W^{2, 1}_q(Q)},\ \forall\  h_1\in W^{2, 1}_q(Q).$$
Thus, for the term in (\ref{qq1}) (with $\phi$ replaced by $y$),  we have 
\begin{eqnarray*}
&&\sum\limits_{i, j,k=1}^{n}\Big|[a^{ij}_{\zeta_k}(y, \nabla y)-
a^{ij}_{\zeta_k}(y_e, \nabla y_e)]y_{x_k x_j} (y-y_e)_{x_i}\Big|_{L^q(Q)}\\[-3mm]
&&\leq C|y|_{W^{2, 1}_p(Q)}|y-y_e|_{C^{1, 0}(\overline{Q})} 
\sum\limits_{i, j,k=1}^{n}\big|a^{ij}_{\zeta_k}(y, \nabla y)-
a^{ij}_{\zeta_k}(y_e, \nabla y_e)\big|_{L^s(Q)}\\[-1mm]
&&\leq C|y-y_e|_{C^{1, 0}(\overline{Q})} |y-y_e|_{W^{1,0}_s(Q)}\leq C|y-y_e|_{C^{1, 0}(\overline{Q})} |y-y_e|_{W^{2,1}_q(Q)}. 
\end{eqnarray*}

Next, for the term in (\ref{qq2}) (with $\phi$ replaced by $y$),  we obtain 
\begin{eqnarray*}
\begin{array}{rl}
&\displaystyle\sum\limits_{i, j=1}^{n}
\Big|\Big[a^{ij}(y, \nabla y)\!-\!a^{ij}(y_e, \nabla y_e)\!-\!a^{ij}_y(y_e, \nabla y_e)(y-y_e)
\!-\!
\sum\limits_{k=1}^{n} a^{ij}_{\zeta_k}(y_e, \nabla y_e)(y-y_e)_{x_k}
\Big]y_{e, x_i x_j}\Big|_{L^q(Q)}\\[-3mm]
&\displaystyle\leq 
C\sum\limits_{i, j=1}^{n}
\Big|a^{ij}(y, \nabla y)\!-\!a^{ij}(y_e, \nabla y_e)\!-\!a^{ij}_y(y_e, \nabla y_e)(y-y_e)\\[-3mm]
&\displaystyle\quad\quad\quad\quad\quad\quad-\sum\limits_{k=1}^{n} a^{ij}_{\zeta_k}(y_e, \nabla y_e)(y-y_e)_{x_k}
\Big|_{L^s(Q)}|y_e|_{W^{2, p}(\Omega)}\\
&\displaystyle\leq C
|y-y_e|_{C^{1, 0}(\overline{Q})}|y-y_e|_{W^{1, 0}_s(Q)}\leq 
C|y-y_e|_{C^{1, 0}(\overline{Q})}|y-y_e|_{W^{2, 1}_q(Q)}.
\end{array}
\end{eqnarray*}
Similarly, for $I_3$,  we have 
\begin{eqnarray*}
&&\Big|\sum\limits_{k=1}^{n}
\Big[
a^{ij}_{\zeta_k}(y, \nabla y)\!-\!a^{ij}_{\zeta_k}(y_e, \nabla y_e)\!-\!a^{ij}_{\zeta_k y}
(y_e, \nabla y_e)(y-y_e)\\[-3mm]
&&\quad\quad\quad\quad\quad\quad\quad\quad\quad-\sum\limits_{\ell=1}^{n} a^{ij}_{\zeta_k \zeta_{\ell}}(y_e, \nabla y_e)(y-y_e)_{x_\ell}
\Big]y_{e, x_k x_j}\Big|_{L^q(Q)}\\
&&\leq C|y-y_e|_{C^{1, 0}(\overline{Q})}|y-y_e|_{W^{1, 0}_s(Q)}|y_e|_{W^{2, p}(\Omega)}
\leq 
C|y-y_e|_{C^{1, 0}(\overline{Q})}|y-y_e|_{W^{2, 1}_q(Q)}.
\end{eqnarray*}
Combining the above estimates yields 
\begin{equation}\label{LIU1}
|G(y)|_{L^q(Q)}+|F_1(y)|_{L^q(Q)}+|F_2(y)|_{L^q(Q)}\leq 
C|y-y_e|_{C^{1, 0}(\overline{Q})}|y-y_e|_{W^{2, 1}_q(Q)}.
\end{equation}
By the $L^q$ estimates for strong solutions to linear parabolic  equations, 
we deduce that 
\begin{eqnarray*}
&&|y(\cdot, \cdot; u)-y_e(\cdot)|_{W^{2, 1}_q(Q)}+|Y(\cdot, \cdot; u)-y_e(\cdot)|_{W^{2, 1}_q(Q)}\\
&&\leq C |u-u_e|_{L^q(\omega\times(0, T))}
+C|y_0-y_e|_{W^{2, q}(\Omega)}+C|y-y_e|_{W^{2,1}_q(Q)}|y-y_e|_{C^{1, 0}(\overline{Q})}\\
&&\leq C |u-u_e|_{L^q(\omega\times(0, T))}
+C|y_0-y_e|_{W^{2, q}(\Omega)}+C|y-y_e|_{W^{2,1}_q(Q)}|y-y_e|_{W^{2,1}_p(Q)}\\
&&\leq C |u-u_e|_{L^q(\omega\times(0, T))}
+C|y_0-y_e|_{W^{2, q}(\Omega)}+C\rho_2|y-y_e|_{W^{2,1}_q(Q)}.
\end{eqnarray*}
Hence, when  $\rho_2$ is sufficiently small,  we 
obtain 
\begin{eqnarray*}
&&|y(\cdot, \cdot; u)-y_e(\cdot)|_{W^{2, 1}_q(Q)}+|Y(\cdot, \cdot; u)-y_e(\cdot)|_{W^{2, 1}_q(Q)}\\
&&\leq C |u-u_e|_{L^q(\omega\times(0, T))}+C|y_0-y_e|_{W^{2, q}(\Omega)}.
\end{eqnarray*}

We choose $q=2$ and get 
\begin{eqnarray*}
&&|y(\cdot, \cdot; u)-y_e(\cdot)|_{W^{2, 1}_2(Q)}+|Y(\cdot, \cdot; u)-y_e(\cdot)|_{W^{2, 1}_2(Q)}\\
&&\leq C |u-u_e|_{L^2(\omega\times(0, T))}+C|y_0-y_e|_{H^{2}(\Omega)}
\leq C L\delta+C\delta\leq C_L\delta,
\end{eqnarray*}
which implies (\ref{sec6}). 

We choose $q=r$. Then,  by (\ref{sec8}), it holds that
\begin{eqnarray*}
&&|y(\cdot, \cdot; u)-y_e(\cdot)|_{W^{2, 1}_r(Q)}
\leq C |u-u_e|_{L^r(\omega\times(0, T))}+C|y_0-y_e|_{W^{2, r}(\Omega)}\leq 
C_L \delta^{\theta_r}+C\delta\leq C_L \delta^{\theta_r}.
\end{eqnarray*}

Furthermore,  recall that $y(\cdot, \cdot; u)-Y(\cdot, \cdot; u)$ satisfies $$
\mathcal{P}(y-Y)=-G(y)+F_1(y)+F_2(y)
$$ subject to  homogeneous boundary  and zero initial conditions. 
Applying the estimates for strong solutions to linear parabolic  equations 
 again together with (\ref{LIU1})  and  (\ref{sec6}),  we conclude 
 \begin{eqnarray*}
 &&|y(\cdot, \cdot; u)-Y(\cdot, \cdot; u)|_{W^{2, 1}_2(Q)}
 \leq C\big(|G(y)|_{L^2(Q)}+|F_1(y)|_{L^2(Q)}+|F_2(y)|_{L^2(Q)}\big)\\
 &&\leq  
 C|y-y_e|_{C^{1, 0}(\overline{Q})}|y-y_e|_{W^{2,1}_2(Q)}\leq  
 C|y-y_e|_{W^{2,1}_r(Q)}|y-y_e|_{W^{2,1}_2(Q)}\leq C_L \delta^{1+\theta_r}.
 \end{eqnarray*}
 This completes the proof of Proposition \ref{prop2}.  \endpf

 \medskip
 
 Note that by (\ref{sec7}),  it follows that
 \begin{equation}\label{sec89}
 |y(\cdot, T; u)-Y(\cdot, T;u)|_{L^2(\Omega)}\leq C_L \delta^{1+\theta_r},\quad\forall\ u\in 
 \mathcal{U}^L_\delta. 
 \end{equation}

Next,  we give the  approximation results for  the cost functionals on 
the set $\mathcal{U}^{L}_{\delta}$.
\begin{proposition}\label{prop4}
For any $u, v\in \mathcal{U}^{L}_{\delta}$ and $r\in (n+2, p)$, 
\begin{eqnarray*}
&&\big|\hat{J}_1(u)-\hat{J}_2(u)\big|\leq C_L \delta^{2+\theta_r};\\
&&\big|\hat{J}_2(u)-\hat{J}_2(v)\big|\leq C_L\delta |u-v|_{L^2(\omega\times(0, T))};\\
&&\big|[\hat{J}_1(u)-\hat{J}_2(u)]-[\hat{J}_1(v)-\hat{J}_2(v)]\big|\leq C_L \delta^{1+\theta_r} |u-v|_{L^2(\omega\times(0, T))}.
\end{eqnarray*}
\end{proposition}
\noindent{\bf Proof. } First, by the definition of cost functionals, for any $u\in \mathcal{U}^{L}_{\delta}$,
\begin{eqnarray*}
&&|\hat{J}_1(u)-\hat{J}_2(u)|\\
&&=\Big|
\frac{\alpha }{2} \int_Q\Big[
|y(x,t; u)-y_d(x, t)|^2-|Y(x,t; u)-y_d(x, t)|^2
\Big]dxdt
\Big|\\
&&\leq \frac{\alpha }{2}|y(\cdot, \cdot; u)-Y(\cdot, \cdot; u)|_{L^2(Q)}|y(\cdot, \cdot; u)+Y(\cdot, \cdot; u)-2y_d(\cdot, \cdot)|_{L^2(Q)}.
\end{eqnarray*}
Hence, by Proposition \ref{prop2},  it holds that
$$
\big|\hat{J}_1(u)-\hat{J}_2(u)\big|\leq C_L \delta^{1+\theta_r}(\delta+|y_d-y_e|_{L^2(Q)})\leq C_L \delta^{2+\theta_r}.
$$

Next,  by Proposition \ref{prop2},  for any $u, v\in \mathcal{U}^{L}_{\delta}$,
\begin{eqnarray*}
&&|\hat{J}_2(u)-\hat{J}_2(v)|\\
&&=\Big|
\frac{\alpha }{2} \int_Q\Big[
|Y(x,t; u)-y_d(x, t)|^2-|Y(x,t; v)-y_d(x, t)|^2
\Big]dxdt\\
&&\quad+\frac{\beta}{2}\int^T_0\int_{\omega} [|u(x, t)-u_e(x)|^2-|v(x, t)-u_e(x)|^2]dxdt
\Big|\\
&&\leq \frac{\alpha}{2} |Y(\cdot, \cdot; u)-Y(\cdot, \cdot; v)|_{L^2(Q)}|Y(\cdot, \cdot; u)+Y(\cdot, \cdot; v)-2y_d(\cdot, \cdot)|_{L^2(Q)}\\
&&\quad+\frac{\beta}{2}|u-u_e+v-u_e|_{L^2(\omega\times(0, T))}|u-v|_{L^2(\omega\times(0, T))}\\
&&\leq C|u-v|_{L^2(\omega\times(0, T))}
(C_L\delta+|y_d-y_e|_{L^2(Q)}+L\delta)\leq C_L \delta |u-v|_{L^2(\omega\times(0, T))}.
\end{eqnarray*}

Furthermore,  for any $u, v\in \mathcal{U}^{L}_{\delta}$, set $h=u-v$, 
$\ell_\epsilon=v+\epsilon(u-v)$,  and $\hat{J}(\cdot)=\hat{J}_1(\cdot)-\hat{J}_2(\cdot)$. We can verify the differentiability of the control-to-state mapping for (\ref{aeq11}), and obtain that
\begin{eqnarray}\label{sec9}
\begin{array}{ll}
&\displaystyle\big|[\hat{J}_1(u)-\hat{J}_2(u)]-[\hat{J}_1(v)-\hat{J}_2(v)]\big|=|\hat{J}(u)-\hat{J}(v)|=\Big|\int^1_0\hat{J}'(v+\epsilon(u-v))(u-v)d\epsilon\Big|\\
&\displaystyle=\Big|\int^1_0\lim\limits_{s\rightarrow 0^+} \frac{\hat{J}(\ell_\epsilon+sh)-\hat{J}(\ell_\epsilon)}{s} d\epsilon
\Big|.
\end{array}
\end{eqnarray}
Let $y_\epsilon$ denote  the solution to (\ref{aeq11}) associated with $u=\ell_\epsilon$. Note that 
\begin{eqnarray*}
&&\displaystyle
\lim\limits_{s\rightarrow 0^+} \frac{\hat{J}(\ell_\epsilon+sh)-\hat{J}(\ell_\epsilon)}{s} \\
&&=\alpha\int_Q [y(x, t; \ell_\epsilon)-y_d(x, t)]Y^\varepsilon_h(x, t)dxdt
-\alpha\int_Q [Y(x, t; \ell_\epsilon)-y_d(x, t)]W_h(x, t)dxdt\\
&&=\alpha\int_Q [y(x, t; \ell_\epsilon)\!-\!Y(x, t; \ell_\epsilon)]Y^\varepsilon_h(x, t)dxdt
\!+\!\alpha\int_Q [Y(x, t; \ell_\epsilon)\!-\!y_d(x, t)][Y^\varepsilon_h(x, t)-W_h(x, t)]dxdt, 
\end{eqnarray*}
where $Y^\varepsilon_h$  satisfies
\begin{eqnarray}\label{c2!}
	\left\{
	\begin{array}{ll}
		Y^\varepsilon_{h, t}-\sum\limits_{i, j=1}^{n}\big(a^{ij}(y_\epsilon, \nabla y_\epsilon)Y^\varepsilon_{h, x_i}\big)_{x_j}
	-\sum\limits_{i, j=1}^{n} (\nabla_{\zeta} a^{ij}(y_\epsilon, \nabla y_\epsilon)\cdot\nabla Y^\varepsilon_h y_{\epsilon, x_i})_{x_j}&\\
		\quad-\sum\limits_{i, j=1}^{n}\big[a^{i j}_y(y_\epsilon, \nabla y_\epsilon)y_{\epsilon, x_i}Y^\varepsilon_h\big]_{x_j}+f_y(y_\epsilon, \nabla y_\epsilon)Y^\varepsilon_h+
		\nabla_\zeta f(y_\epsilon, \nabla y_\epsilon)\cdot\nabla Y^\varepsilon_h=\chi_{\omega}h	
		&\mbox{ in }Q, \\ \ns
		Y^\varepsilon_h=0 &\mbox{ on }\Sigma, \\ \ns
		Y^\varepsilon_h(x, 0)=0 &\mbox{ in }\Omega,
	\end{array}
	\right.
\end{eqnarray}
and  $W_h$ satisfies 
\begin{eqnarray}\label{aeq1*!}
	\left\{
	\begin{array}{ll}
		W_{h, t}\!-\!\sum\limits_{i, j=1}^{n}\Big\{
		a^{i j}(y_e, \nabla y_e)W_{h, x_i} \!+\!\Big[
		a^{i j}_y(y_e, \nabla y_e)W_h
		\!+\!\nabla_\zeta a^{ij}(y_e, \nabla y_e)\cdot \nabla W_h
		\Big]y_{e, x_i}\Big\}_{x_j} & \\ \ns
	\quad
	+f_y(y_e, \nabla y_e)W_h+\nabla_\zeta f(y_e, \nabla y_e)
	\cdot \nabla W_h=\chi_{\omega} h &\mbox{ in }Q, \\ \ns
		W_h=0 &\mbox{ on }\Sigma, \\ \ns
		W_h(x, 0)=0 &\mbox{ in }\Omega. 
	\end{array}
	\right.
\end{eqnarray}

Since $\ell_\epsilon\in \mathcal{U}^{L}_{\delta}$,  
by (\ref{sec7}),  $|y_\epsilon-y_e|_{C^{1, 0}(\overline{Q})}\leq C|y_\epsilon-y_e|_{W^{2, 1}_r(Q)}\leq C_L \delta^{\theta_r}$.
Furthermore, by the energy estimates for weak solutions to the linear parabolic equation (\ref{c2!}) and the linear equation satisfied  by $Y^\varepsilon_h-W_h$, 
we have 
\begin{equation}\label{s1}
|Y^\varepsilon_h|_{L^2(0, T; H^1_0(\Omega))}\leq C_L |h|_{L^2(\omega\times(0, T))},
\end{equation}
and 
\begin{equation}\label{s2}
|Y^\varepsilon_h-W_h|_{L^2(Q)}\leq C_L |y_\epsilon-y_e|_{C^{1, 0}(\overline{Q})}|Y^\varepsilon_h|_{L^2(0, T; H^1_0(\Omega))}
\leq C_L \delta^{\theta_r}|h|_{L^2(\omega\times(0, T))}.
\end{equation}
Additionally,  by (\ref{sec7}) and (\ref{sec6}),
\begin{equation}\label{s3}
|y(\cdot, \cdot; \ell_\epsilon)-Y(\cdot, \cdot; \ell_\epsilon)|_{L^2(Q)}\leq C_L \delta^{1+\theta_r},
\end{equation}
and 
\begin{equation}\label{s4}
|Y(\cdot, \cdot; \ell_\epsilon)-y_d(\cdot, \cdot)|_{L^2(Q)}\leq C_L \delta.
\end{equation}
Substituting (\ref{s1})--(\ref{s4}) into (\ref{sec9}), we obtain 
$$
\displaystyle\big|[\hat{J}_1(u)-\hat{J}_2(u)]-[\hat{J}_1(v)-\hat{J}_2(v)]\big|\leq C_L \delta^{1+\theta_r} |h|_{L^2(\omega\times(0, T))}.
$$
This completes the proof of Proposition \ref{prop4}.  \endpf

\medskip

By the proof of Proposition \ref{prop1},   
 $u_e\in \mathcal{U}^1_{ad}\cap \mathcal{U}^2_{ad}$. Moreover,  
 by (\ref{sec6}), 
it follows that 
\begin{eqnarray}\label{60}
\begin{array}{rl}
&\displaystyle \hat{J}_1(u_e)+\hat{J}_2(u_e)\\
&\displaystyle\leq 
C\big(|y(\cdot, \cdot; u_e)-y_e|^2_{L^2(Q)}+|Y(\cdot, \cdot; u_e)-y_e|^2_{L^2(Q)}+|y_d-y_e|^2_{L^2(Q)}\big)\leq 
C_1^* \delta^2,
\end{array}
\end{eqnarray}
where $C_1^*$ is a constant depending only on $\alpha$, $\beta$, 
$n$, $T$, $\Omega$, $\omega$, $p$, $y_e$, $u_e$, $a^{i j}$ and $f$.

\medskip

From now on,  we fix the constants $C_1^*$ in  (\ref{60}) and  $L>\sqrt{2C_1^*/\beta}$. 
Then we have the following results regarding  the approximate controls.
\begin{proposition}\label{prop8}
For any optimal pair $(\bar{u}, \bar{y})$ of ${\bf (\hat{P}_1)}$ and the unique optimal pair $(\bar{v}, \bar{Y})$ of ${\bf (\hat{P}_2)}$, it holds that  for sufficiently small $\delta$,
\begin{equation}\label{61}
|\bar{u}-u_e|_{L^2(\omega\times(0, T))}+|\bar{v}-u_e|_{L^2(\omega\times(0, T))}
+|\bar{y}-y_e|_{W^{2, 1}_2(Q)}+|\bar{Y}-y_e|_{W^{2, 1}_2(Q)}\leq C\delta. 
\end{equation}
Moreover, there exist controls $\tilde{v}\in\mathcal{U}^2_{ad}\cap \mathcal{U}^L_\delta$ and 
$\tilde{u}\in\mathcal{U}^1_{ad}\cap \mathcal{U}^L_\delta$ such that
\begin{equation}\label{62}
|\tilde{v}-\bar{u}|_{L^2(\omega\times(0, T))}
+|\tilde{u}-\bar{v}|_{L^2(\omega\times(0, T))}\leq C\delta^{1+\theta_r}. 
\end{equation}
\end{proposition}
\noindent{\bf Proof. } First, by (\ref{60}), 
$$
\displaystyle\frac{\beta}{2} |\bar u-u_e|^2_{L^2(\omega\times(0, T))}\leq 
\hat{J}_1(\bar u)\leq \hat{J}_1(u_e)\leq C_1^* \delta^2,
$$
and
$$
\displaystyle\frac{\beta}{2} |\bar v-u_e|^2_{L^2(\omega\times(0, T))}\leq 
\hat{J}_2(\bar v)\leq \hat{J}_2(u_e)\leq C_1^* \delta^2.
$$
This implies 
$\bar{u}, \bar{v}\in\mathcal{U}^L_\delta$ with the fixed constant $L>\sqrt{2C_1^*/\beta}$. 
Further, by (\ref{sec6}), 
$$
|\bar{y}-y_e|_{W^{2, 1}_2(Q)}+|\bar{Y}-y_e|_{W^{2, 1}_2(Q)}\leq C\delta.
$$
Hence, (\ref{61}) holds.

On the other hand, define
$
\tilde{v}=(1-\beta_1)\bar{u}+\beta_1 u_e$  and 
$\tilde{u}=(1-\beta_2)\bar{v}+\beta_2 u_e$
with $$
\displaystyle\beta_1=\frac{\hat{C}\delta^{1+\theta_r}}{\hat{C}\delta^{1+\theta_r}+c_0\delta} \quad \mbox{ and } \quad \beta_2=\frac{\hat{C}\delta^{1+\theta_r}}{c_0\delta},
$$
where $\hat{C}$ is a fixed constant satisfying  (\ref{sec89}) with 
 $C_L$ 
 replaced by $\hat{C}$  (for the  fixed constant $L$ above). 
When $\delta$ is sufficiently small, $\beta_2<1$, 
which implies  $\tilde{v}, \tilde{u}\in \mathcal{U}_{ad}\cap \mathcal{U}^L_\delta$. 
Moreover, by (\ref{sec89}),
\begin{eqnarray*}
&&|Y(\cdot, T; \tilde{v})-y_T(\cdot)|_{L^2(\Omega)}
\leq (1-\beta_1)|Y(\cdot, T; \bar{u})-y_T(\cdot)|_{L^2(\Omega)}
+\beta_1 |Y(\cdot, T; u_e)-y_T(\cdot)|_{L^2(\Omega)}\\
&&\leq (1-\beta_1)\Big[|y(\cdot, T; \bar{u})\!-\!y_T(\cdot)|_{L^2(\Omega)}\!+\!
|y(\cdot, T; \bar{u})\!-\!Y(\cdot, T; \bar{u})|_{L^2(\Omega)}\Big]\\
&&\quad\!+\!\beta_1 |Y(\cdot, T; u_e)\!-\!y_T(\cdot)|_{L^2(\Omega)}\\
&&\leq (1-\beta_1)(\kappa\delta+\hat{C}\delta^{1+\theta_r})+\beta_1(\kappa\delta-c_0\delta)=
\kappa\delta, 
\end{eqnarray*}
and 
\begin{eqnarray*}
&&|Y(\cdot, T; \tilde{u})-y_T(\cdot)|_{L^2(\Omega)}
\leq (1-\beta_2)|Y(\cdot, T; \bar{v})-y_T(\cdot)|_{L^2(\Omega)}
+\beta_2 |Y(\cdot, T; u_e)-y_T(\cdot)|_{L^2(\Omega)}\\
&&\leq (1-\beta_2)\kappa\delta+\beta_2(\kappa\delta-c_0\delta)
=\kappa\delta-\hat{C}\delta^{1+\theta_r}.
\end{eqnarray*}
This, together with (\ref{sec89}), indicates that 
$
|y(\cdot, T; \tilde{u})-y_T(\cdot)|_{L^2(\Omega)}\leq \kappa\delta.
$
Thus, $\tilde{v}\in\mathcal{U}^2_{ad}\cap \mathcal{U}^L_\delta$ and 
$\tilde{u}\in\mathcal{U}^1_{ad}\cap \mathcal{U}^L_\delta$.

Furthermore, by calculation, 
\begin{eqnarray*}
&&|\tilde{v}-\bar{u}|_{L^2(\omega\times(0, T))}
+|\tilde{u}-\bar{v}|_{L^2(\omega\times(0, T))}=\beta_1|\bar{u}-u_e|_{L^2(\omega\times(0, T))}
+\beta_2|\bar{v}-u_e|_{L^2(\omega\times(0, T))}\leq  C\delta^{1+\theta_r}.
\end{eqnarray*}
This completes the proof of Proposition \ref{prop8}.  \endpf

\medskip

We are now in a position to prove Theorem \ref{th1}.

\medskip

\noindent{\bf Proof of Theorem \ref{th1}. } First,  for any $v\in\mathcal{U}^2_{ad}$,
set $\hat{h}=v-\bar{v}$.  Then $Y(\cdot, \cdot; v)=Y(\cdot, \cdot; \bar{v})+W^{\hat{h}}(\cdot, \cdot)$, where 
$W^{\hat{h}}$ is the solution to (\ref{aeq1*!})  with $h=\hat{h}$.  Hence, 
\begin{eqnarray*}
&&\hat{J}_2(v)-\hat{J}_2(\bar{v})\\
&&=\alpha\int_Q[Y(x, t; \bar{v})-y_d(x, t)]W^{\hat{h}}(x, t)dxdt+\beta\int^T_0\int_{\omega}
[\bar{v}(x, t)-u_e(x)]\hat{h}(x, t)dxdt\\
&&\quad+\frac{\alpha}{2}\int_Q |W^{\hat{h}}(x, t)|^2dxdt
+\frac{\beta}{2}\int^T_0\int_\omega |\hat{h}(x, t)|^2 dxdt.
\end{eqnarray*}
Note that 
\begin{eqnarray*}
&&\lim\limits_{s\rightarrow 0^+}\frac{\hat{J}_2(\bar{v}+s(v-\bar{v}))-\hat{J}_2(\bar{v})}{s}\\
&&=
\alpha\int_Q[Y(x, t; \bar{v})-y_d(x, t)]W^{\hat{h}}(x, t)dxdt+\beta\int^T_0\int_{\omega}
[\bar{v}(x, t)-u_e(x)]\hat{h}(x, t)dxdt\geq 0.
\end{eqnarray*}
Therefore,  by Proposition \ref{prop4}, (\ref{61}) and (\ref{62}), 
\begin{eqnarray*}
&&\frac{\beta}{2}\int^T_0\int_\omega |\tilde{v}(x, t)-\bar{v}(x, t)|^2 dxdt
\leq \hat{J}_2(\tilde{v})-\hat{J}_2(\bar{v})\\
&&= [\hat{J}_2(\tilde v)-\hat{J}_2(\bar u)]+[\hat{J}_1(\bar u)-\hat{J}_1(\tilde u)]+[\hat{J}_2(\tilde u)-\hat{J}_2(\bar v)]
+[\hat{J}(\tilde u)-\hat{J}(\bar u)]\\
&&\leq C\delta|\tilde{v}-\bar{u}|_{L^2(\omega\times(0, T))}+C\delta|\tilde{u}-\bar{v}|_{L^2(\omega\times(0, T))}+C\delta^{1+\theta_r}|\tilde{u}-\bar{u}|_{L^2(\omega\times(0, T))}\\
&&\leq C \delta^{2+\theta_r}+
C\delta^{1+\theta_r}(|\bar{u}-\bar{v}|_{L^2(\omega\times(0, T))}+ 
\delta^{1+\theta_r})\\
&&\leq C \delta^{2+\theta_r}+
C\delta^{1+\theta_r}(|\bar{u}-u_e|_{L^2(\omega\times(0, T))}+
 |\bar{v}-u_e|_{L^2(\omega\times(0, T))}+
\delta^{1+\theta_r})
\leq C\delta^{2+\theta_r}.
\end{eqnarray*}
Thus,  by (\ref{62}) again, 
\begin{eqnarray*}
&&|\bar{u}-\bar{v}|_{L^2(\omega\times(0, T))}\leq |\tilde{v}-\bar{v}|_{L^2(\omega\times(0, T))}
+|\bar{u}-\tilde{v}|_{L^2(\omega\times(0, T))}
\leq C \delta^{1+\theta_r/2}+C\delta^{1+\theta_r}\leq C \delta^{1+\theta_r/2}.
\end{eqnarray*}

Furthermore, by (\ref{sec7}), it follows that
\begin{eqnarray*}
&&|\bar{y}-\bar{Y}|_{W^{2, 1}_2(Q)}\leq |y(\cdot, \cdot; \bar{u})-Y(\cdot, \cdot; \bar{u})|_{W^{2, 1}_2(Q)}+ |Y(\cdot, \cdot; \bar{u})-Y(\cdot, \cdot; \bar{v})|_{W^{2, 1}_2(Q)}\\
&&\leq C\delta^{1+\theta_r}+C|\bar{u}-\bar{v}|_{L^2(\omega\times(0, T))}
\leq C\delta^{1+\theta_r}+C\delta^{1+\theta_r/2}\leq C \delta^{1+\theta_r/2}.
\end{eqnarray*}
Fixing $r\in (n+2, p)$ and defining $\theta^*=\theta_r/2 \in (0, 1)$, we obtain
$$
|\bar{u}-\bar{v}|_{L^2(\omega\times(0, T))}+|\bar{y}-\bar{Y}|_{W^{2, 1}_2(Q)}
\leq C \delta^{1+\theta^*}.
$$
This completes the proof of Theorem \ref{th1}. \endpf

\section{Proof of Theorem \ref{th2}}\label{Sect4}

In this section, we shall give a proof of Theorem \ref{th2}. 
For simplicity of presentation,  we first introduce some notation. 
For any $u\in\mathcal{U}_{ad}$, denote by $y_u(\cdot, \cdot)=y(\cdot, \cdot; u)$ the solution 
to (\ref{aeq11}). 
For any $h\in L^p(\omega\times(0, T))$, denote by $W_h$ the solution to 
 (\ref{aeq1*!}).  For any $w\in W^{2, 1}_p(Q)$,  define  
 \begin{eqnarray*}
&&\mathcal{P}_u w=
 w_{t}-\sum\limits_{i, j=1}^{n}\Big\{
		a^{i j}(y_u, \nabla y_u)w_{x_i} + \Big[
		a^{i j}_y(y_u, \nabla y_u)w
		+\nabla_\zeta a^{ij}(y_u, \nabla y_u)\cdot \nabla w
		\Big]y_{u, x_i}\Big\}_{x_j}  \\ 
	&&\quad\quad\quad
	+f_y(y_u, \nabla y_u)w+\nabla_\zeta f(y_u, \nabla y_u)
	\cdot \nabla w,
\end{eqnarray*}
\begin{eqnarray*}
&&\mathcal{P}^*_u w=
 w_{t}+\sum\limits_{i, j=1}^{n} \big(a^{ij}(y_u, \nabla y_u)w_{x_i}\big)_{x_j}
 -\sum\limits_{i, j=1}^{n} a^{ij}_y(y_u, \nabla y_u)y_{u, x_i}w_{x_j}
 \\
 &&\quad\quad\quad+\sum\limits_{i, j, k=1}^{n}\big[
 a^{ij}_{\zeta_k}(y_u, \nabla y_u) y_{u, x_i}w_{x_j}
 \big]_{x_k}
	-f_y(y_u, \nabla y_u)w+
	\sum\limits_{k=1}^{n}\big[
	f_{\zeta_k}(y_u, \nabla y_u) w
	\big]_{x_k},
	\end{eqnarray*}
	and 
	\begin{eqnarray*}
&&\mathcal{P}^*_e w=
 w_{t}+\sum\limits_{i, j=1}^{n} \big(a^{ij}(y_e, \nabla y_e)w_{x_i}\big)_{x_j}
 -\sum\limits_{i, j=1}^{n} a^{ij}_y(y_e, \nabla y_e)y_{e, x_i}w_{x_j}
 \\
 &&\quad\quad\quad+\sum\limits_{i, j, k=1}^{n}\big[
 a^{ij}_{\zeta_k}(y_e, \nabla y_e) y_{e, x_i}w_{x_j}
 \big]_{x_k}
	-f_y(y_e, \nabla y_e)w+
	\sum\limits_{k=1}^{n}\big[
	f_{\zeta_k}(y_e, \nabla y_e) w
	\big]_{x_k}.
	\end{eqnarray*}
For any $h\in L^p(\omega\times(0, T))$,  denote by $Y^u_h\in W^{2, 1}_p(Q)$ the solution to 
the following linear equation: 
\begin{eqnarray}\label{NEWL1}
	\left\{
	\begin{array}{ll}
		\mathcal{P}_u Y^u_h=\chi_{\omega}h	
		&\mbox{ in }Q, \\ \ns
		Y^u_h=0 &\mbox{ on }\Sigma, \\ \ns
		Y^u_h(x, 0)=0 &\mbox{ in }\Omega.
	\end{array}
	\right.
\end{eqnarray}
Furthermore, set
$$
\displaystyle 
G_1(u)=\frac{1}{2}|y(\cdot, T; u)-y_T(\cdot)|^2_{L^2(\Omega)}-\frac{1}{2}\kappa^2\delta^2\ \mbox{ and }\ 
G_2(v)=\frac{1}{2}|Y(\cdot, T; v)-y_T(\cdot)|^2_{L^2(\Omega)}-\frac{1}{2}\kappa^2\delta^2.
$$
In what follows, for a continuously differentiable functional $\mathcal{J}: \mathbb{X}\rightarrow \mathbb{R}$, 
define $$\mathcal{J}'(u)h\triangleq \lim\limits_{s\rightarrow 0^+}
\frac{\mathcal{J}(u+sh)-\mathcal{J}(u)}{s},\quad\forall\ u, h\in \mathbb{X}.$$

As preliminaries, we establish the following lemma on directional derivatives. 
\begin{lemma}\label{lemmaL1} 
For sufficiently small $\delta$, 
 if $G_1(\bar{u})=0$,   then
 $\displaystyle G'_1(\bar{u})(u_e-\bar{u})\leq -\frac{1}{2}c_0\kappa \delta^2$;
and if $G_2(\bar{v})=0$,   then 
 $\displaystyle G'_2(\bar{v})(u_e-\bar{v})\leq -c_0\kappa \delta^2$.
\end{lemma}

\noindent{Proof. }  First, by the energy estimates used in  (\ref{s1}) and (\ref{s2}), and 
 (\ref{sec7}) and (\ref{61}),  we obtain 
$$
\big|
Y^{\bar{u}}_{u_e-\bar{u}}(\cdot, T)-W_{u_e-\bar{u}}(\cdot, T)
\big|_{L^2(\Omega)}\leq C|\bar{y}-y_e|_{C^{1, 0}(\overline{Q})} |u_e-\bar{u}|_{L^2(\omega\times(0, T))}
\leq C\delta^{1+\theta_r}, 
$$
which, together with (\ref{sec7}), implies 
\begin{eqnarray*}
&&\big|
Y^{\bar{u}}_{u_e-\bar{u}}(\cdot, T)-[Y(\cdot, T; u_e)-\bar{y}(\cdot, T)]
\big|_{L^2(\Omega)}\\
&&=\big|
[Y^{\bar{u}}_{u_e-\bar{u}}(\cdot, T)-W_{u_e-\bar{u}}(\cdot, T)]+[Y(\cdot, T; u_e)-Y(\cdot, T; \bar{u})]
-[Y(\cdot, T; u_e)-\bar{y}(\cdot, T)]
\big|_{L^2(\Omega)}\\
&&\leq C\big|
Y^{\bar{u}}_{u_e-\bar{u}}(\cdot, T)-W_{u_e-\bar{u}}(\cdot, T)\big|_{L^2(\Omega)}
+C\big|
Y(\cdot, T; \bar{u})-\bar{y}(\cdot, T)
\big|_{L^2(\Omega)}\leq C\delta^{1+\theta_r}.
\end{eqnarray*}

Therefore, by the definitions of $G'_1(\bar{u})(u_e-\bar{u})$
 and $G'_2(\bar{v})(u_e-\bar{v})$,  when 
 $\delta$ is sufficiently small,   since $G_1(\bar{u})=0$,we have 
\begin{eqnarray*}
&&G'_1(\bar{u})(u_e-\bar{u})=\int_{\Omega} [\bar{y}(x, T)-y_T(x)]Y^{\bar{u}}_{u_e-\bar{u}}(x, T)dx\\
&&\leq -|\bar{y}(\cdot, T)-y_T(\cdot)|^2_{L^2(\Omega)}
+|\bar{y}(\cdot, T)-y_T(\cdot)|_{L^2(\Omega)}|Y(\cdot, T; u_e)-y_T(\cdot)|_{L^2(\Omega)}\\
&&\quad+|\bar{y}(\cdot, T)-y_T(\cdot)|_{L^2(\Omega)}
|Y^{\bar{u}}_{u_e-\bar{u}}(\cdot, T)-Y(\cdot, T; u_e)+\bar{y}(\cdot, T)|_{L^2(\Omega)}\\
&&\leq -\kappa^2\delta^2+\kappa\delta(\kappa\delta-c_0\delta)+C\delta^{2+\theta_r}
\leq -\frac{1}{2}\kappa c_0\delta^2,
\end{eqnarray*}
and since $G_2(\bar{v})=0$, it holds that
\begin{eqnarray*}
&&G'_2(\bar{v})(u_e-\bar{v})=\int_{\Omega} [Y(x, T; \bar{v})-y_T(x)]
[Y(x, T; u_e)-Y(x, T; \bar{v})]dx\\
&&=-\int_{\Omega} |Y(x, T; \bar{v})-y_T(x)|^2dx+
\int_{\Omega}[Y(x, T; \bar{v})-y_T(x)][Y(x, T; u_e)-y_T(x)]dx
\\
&&\leq -\kappa^2\delta^2+\kappa\delta(\kappa\delta-c_0\delta)= -\kappa c_0\delta^2.
\end{eqnarray*}
This finishes the proof. \endpf

\medskip

Next, we derive  the optimality  conditions for the optimal controls. 
\begin{proposition}\label{PropN1}
If $\bar{u}$ and $\bar{v}$ 
are interior points of $\mathcal{U}_{ad}$, then there exist two constants $\mu_1, \mu_2\geq 0$ such that
\begin{equation}\label{NEWL2}
\chi_{\omega}\phi_1+\beta(\overline{u}-u_e)=0\ \mbox{ and }\ 
\chi_{\omega}\phi_2+\beta(\overline{v}-u_e)=0\quad \mbox{a.e. in }\ \omega\times(0, T),
\end{equation}
where $\phi_1$ and $\phi_2$ are weak solutions to the following adjoint equations: 
\begin{eqnarray*}
	\left\{
	\begin{array}{ll}
		\mathcal{P}^*_{\bar{u}} \phi_1=-\alpha(\bar{y}-y_d)
		&\mbox{ in }Q, \\ \ns
		\phi_1=0 &\mbox{ on }\Sigma, \\ \ns
		\phi_1(x, T)=\mu_1[\bar{y}(x, T)-y_T(x)] &\mbox{ in }\Omega,
	\end{array}
	\right.\quad\mbox{and}\quad
	\left\{
	\begin{array}{ll}
		\mathcal{P}^*_{e} \phi_2=-\alpha(\bar{Y}-y_d)
		&\mbox{ in }Q, \\ \ns
		\phi_2=0 &\mbox{ on }\Sigma, \\ \ns
		\phi_2(x, T)=\mu_2[\bar{Y}(x, T)-y_T(x)] &\mbox{ in }\Omega.
	\end{array}
	\right.
\end{eqnarray*}
\end{proposition}
\noindent{\bf Proof. } First, we shall show that there exist two constants $\mu_1, \mu_2\geq 0$ such that
\begin{equation}\label{NEWL4}
\hat{J}_1'(\bar{u})h+\mu_1 G'_1(\bar{u})h=\hat{J}_2'(\bar{v})h+\mu_2 G'_2(\bar{v})h=0,
\quad\forall\ h\in L^p(\omega\times(0, T)),
\end{equation}
with $\mu_1 G_1(\bar{u})=\mu_2 G_2(\bar{v})=0$. 
 We illustrate the argument for the part involving    $\hat{J}_1$ and $G_1$; 
 the part involving  $\hat{J}_2$ and $G_2$ follows in the same manner.

Since $\bar{u}$ is an interior point of $\mathcal{U}_{ad}$, 
there exists a closed  neighborhood $\hat{B}$ centered at  
$\bar{u}$ in $L^p(\omega\times(0, T))$ such that $\hat{B}\subseteq\mathcal{U}_{ad}$.
If $G_1(\bar{u})<0$, then $|y(\cdot, T; \bar{u})-y_T(\cdot)|_{L^2(\Omega)}<\kappa\delta$. 
For any $h\in  L^p(\omega\times(0, T))$, we have 
 $\bar{u}\pm sh\in\hat{B}$ for sufficiently small $s>0$, and 
$|y(\cdot, T; \bar{u}\pm sh)-y_T(\cdot)|_{L^2(\Omega)}<\kappa\delta$.
This implies  that $\bar{u}\pm sh\in\mathcal{U}^1_{ad}$, and 
$$
\lim\limits_{s\rightarrow 0^+}\frac{\hat{J}_1(\bar{u}\pm sh)-\hat{J}_1(\bar{u})}{s}
=\pm \hat{J}'_1(\bar{u})h\geq 0.
$$
Hence, $\hat{J}'_1(\bar{u})h=0$.  Choosing
 $\mu_1=0$,   we see that  (\ref{NEWL4}) holds for the first relation.

Now, assume that $G_1(\bar{u})=0$.  We define 
$\mathcal{C}=\Big\{\ u\in \hat{B}\ \Big|\ 
 |y(\cdot, T; u)-y_T(\cdot)|_{L^2(\Omega)}\leq \kappa\delta \  \Big\}$. 
Then, $\mathcal{C}$ is a closed subset of $L^p(\omega\times(0, T))$,  and 
$\hat{J}_1(\bar{u})\leq \hat{J}_1(u)$ for all $u\in \mathcal{C}$. 
By Ekeland's variational principle,  for each $\epsilon>0$, 
we may find  $u_{\epsilon}\in \mathcal{C}$ such that $|u_{\epsilon}-\bar{u}|_{L^p(\omega\times(0, T))}\leq\epsilon$, and 
\begin{equation}\label{NEWL5}
\hat{J}_1(v)\geq \hat{J}_1(u_{\epsilon})-\epsilon |v-u_{\epsilon}|_{L^p(\omega\times(0, T))}, \quad 
\forall\ v\in\mathcal{C}.
\end{equation}
Indeed,  for all sufficiently small $\epsilon$, 
$u_{\epsilon}$  lies in the interior of  $\hat{B}.$

In the case where $G_1(u_{\epsilon})<0$, for any given $h\in L^p(\omega\times(0, T))$ and 
sufficiently small $s>0$, we have $u_\epsilon\pm sh\in\mathcal{C}$. Hence, by (\ref{NEWL5}), 
$\hat{J}_1(u_\epsilon\pm sh)\geq \hat{J}_1(u_{\epsilon})-\epsilon s 
|h|_{L^p(\omega\times(0, T))}.
$
Dividing by $s$ and letting $s\rightarrow 0^+$ yields
 $|\hat{J}'_1(u_\epsilon)h|\leq \epsilon |h|_{L^p(\omega\times(0, T))}$. Thus,  taking 
   $\mu_\epsilon=0$,  we obtain 
\begin{equation}\label{NEWL7}
|\hat{J}'_1(u_\epsilon)+\mu_\epsilon G'_1(u_\epsilon)|_{\mathbb{X}'}\leq \epsilon \mbox{ with } 
\mathbb{X}' \mbox{ denoting  the dual space of } L^p(\omega\times(0, T)). 
\end{equation}

In the case where 
$G_1(u_{\epsilon})=0$, 
by Lemma \ref{lemmaL1}, we have  
$G'_1(u_{\epsilon})(u_e-\bar{u})\leq -\frac{1}{4}c_0\kappa \delta^2$ 
for sufficiently small $\epsilon$.
For any $\hat{z}\in L^p(\omega\times(0, T))$, set 
$$
\hat{a}=\frac{G'_1(u_\epsilon)\hat{z}}{G_1'(u_\epsilon)(u_e-\bar{u})}, \ 
\hat{h}=\hat{z}-\hat{a}(u_e-\bar{u})\ \mbox{ and }\ 
\lambda_{\epsilon}=-\frac{\hat{J}'_1(u_\epsilon)(u_e-\bar{u})}{G'_1(u_\epsilon)(u_e-\bar{u})}.
$$
It is straightforward to verify  that 
\begin{equation}\label{NEWL6}
G'_1(u_\epsilon)\hat{h}=0\quad\mbox{and}\quad [\hat{J}'_1(u_\epsilon)
+\lambda_\epsilon G'_1(u_\epsilon)](\hat{z})=\hat{J}'_1(u_\epsilon)\hat{h}.
\end{equation}
Hence, for sufficiently small $s>0$, 
$
G'_1(u_\epsilon)(\pm \hat{h}+s(u_e-\bar{u}))=sG'_1(u_\epsilon)(u_e-\bar{u})<0.
$
This implies  that for sufficiently small $\tau>0$, we have 
$
G_1(u_\epsilon+\tau[\pm \hat{h}+s(u_e-\bar{u})])<0, 
$ and therefore, by (\ref{NEWL5}), 
$\hat{J}'_1(u_{\epsilon})[\pm \hat{h}+s(u_e-\bar{u})]\geq -\epsilon|\pm \hat{h}+
s(u_e-\bar{u})|_{L^p(\omega\times(0, T))}$. 
Letting $s\rightarrow 0^+$  gives $|\hat{J}'_1(u_\epsilon)\hat{h}|\leq \epsilon 
|\hat{h}|_{L^p(\omega\times(0, T))}$. 
By (\ref{NEWL6}),  it follows that 
$$
|[\hat{J}'_1(u_\epsilon)
+\lambda_\epsilon  G'_1(u_\epsilon)](\hat{z})|
\leq \epsilon\Big(1+\frac{4|G'_1(u_\epsilon)|_{\mathbb{X}'}
|u_e-\bar{u}|_{L^p(\omega\times(0, T))}}{c_0\kappa\delta^2}\Big) 
|\hat{z}|_{L^p(\omega\times(0, T))}.
$$
Since $u_\epsilon\rightarrow \bar{u}$ in $L^p(\omega\times(0, T))$ as $\epsilon\rightarrow 0$, and 
$\hat{J}_1$ and $G_1$ are continuously differentiable, 
 $\hat{J}'_1(u_\epsilon)$ and $G_1'(u_\epsilon)$ are bounded  with respect to $\epsilon$. 
Hence, 
\begin{equation}\label{NEWL8}
\hat{J}'_1(u_\epsilon)
+\lambda_\epsilon G'_1(u_\epsilon)\rightarrow 0 \mbox{  in  } \mathbb{X}',  \mbox{ as  } 
\epsilon\rightarrow 0.
\end{equation}

If $\lambda_\epsilon<0$,  then by (\ref{NEWL5}), 
$0>\hat{J}'_1(u_\epsilon)(u_e-\bar{u})\geq -\epsilon|u_e-\bar{u}|_{L^p(\omega\times(0, T))}$, 
so 
$$
|\lambda_\epsilon|=\frac{-\hat{J}'_1(u_\epsilon)(u_e-\bar{u})}{-G'_1(u_\epsilon)(u_e-\bar{u})}
\leq \frac{\epsilon|u_e-\bar{u}|_{L^p(\omega\times(0, T))}}{\frac{1}{4}c_0\kappa \delta^2}.$$ 
Hence, 
$$
|\hat{J}'_1(u_\epsilon)|_{\mathbb{X}'}\leq |\hat{J}'_1(u_\epsilon)
+\lambda_\epsilon G'_1(u_\epsilon)|_{\mathbb{X}'}+|\lambda_\epsilon||G'_1(u_\epsilon)|_{\mathbb{X}'}
\rightarrow 0, \quad\mbox{as } \epsilon\rightarrow 0.$$
Setting $\mu_\epsilon=\max\{0, \lambda_\epsilon\}$,  and 
combining (\ref{NEWL7})
and (\ref{NEWL8}) with the above estimate, we obtain 
$$\hat{J}'_1(u_\epsilon)
+\mu_\epsilon G'_1(u_\epsilon)\rightarrow 0, \quad\mbox{as } \epsilon\rightarrow 0.
$$
Since $\{\mu_\epsilon\}_{\epsilon>0}$ is bounded, there exists a $\mu_1\geq 0$ 
and a subsequence (still denoted by $\{\mu_\epsilon\}_{\epsilon>0}$) such that
$\mu_\epsilon\rightarrow \mu_1$ as $\epsilon\rightarrow 0^+$. 
Furthermore, 
$\hat{J}_1'(\bar{u})h+\mu_1 G'_1(\bar{u})h=0$ with 
$\mu_1 G_1(\bar{u})=0$.

From (\ref{NEWL4}),  for any $h\in L^p(\omega\times(0, T))$, 
\begin{equation}\label{NEWL11}
\alpha\int_Q (\bar{y}-y_d)Y^{\bar{u}}_h dxdt+
\beta\int^T_0\int_{\omega} (\bar{u}-u_e)h dxdt+\mu_1\int_{\Omega} [\bar{y}(x, T)-y_T(x)]
Y^{\bar{u}}_h(x, T)dx=0,
\end{equation}
and 
\begin{equation}\label{NEWL11+}
\alpha\int_Q (\bar{Y}-y_d)W_h dxdt+
\beta\int^T_0\int_{\omega} (\bar{v}-u_e)h dxdt+\mu_2\int_{\Omega} [\bar{Y}(x, T)-y_T(x)]
W_h(x, T)dx=0.
\end{equation}
By  duality between the forward  equations governed by $Y^{\bar{u}}_h$ and $W_h$, 
and their corresponding adjoint 
equations, we get the desired 
optimality condition  (\ref{NEWL2}). \endpf

\medskip

Finally, let us prove Theorem \ref{th2}.

\medskip

\noindent{\bf Proof of Theorem \ref{th2}. }
The whole proof is divided into four parts. 

\smallskip

\noindent{\bf Step 1. } First,  we establish  uniform estimates for the multipliers.
 By the energy estimates for (\ref{NEWL1}) and (\ref{aeq1*!}), and 
(\ref{61}), we have
\begin{eqnarray*}
&&|\hat{J}'_1(\bar{u})(u_e-\bar{u})|+|\hat{J}'_2(\bar{v})(u_e-\bar{v})|\\
&&\leq \alpha|\bar{y}-y_d|_{L^2(Q)}|Y^{\bar{u}}_{u_e-\bar{u}}|_{L^2(Q)}
+\alpha|\bar{Y}-y_d|_{L^2(Q)}|W_{u_e-\bar{v}}|_{L^2(Q)}\\
&&\quad+\beta\big(|\bar{u}-u_e|^2_{L^2(\omega\times(0, T))}+
|\bar{v}-u_e|^2_{L^2(\omega\times(0, T))}\big)
\\
&&\leq C\big(|\bar{u}-u_e|^2_{L^2(\omega\times(0, T))}+
|\bar{v}-u_e|^2_{L^2(\omega\times(0, T))}
+|\bar{y}-y_d|^2_{L^2(Q)}+|\bar{Y}-y_d|^2_{L^2(Q)}\big)
\leq C
\delta^2.
\end{eqnarray*}
If $\mu_1>0$, then $G_1(\bar u)=0$. Applying Lemma \ref{lemmaL1} and (\ref{NEWL4}), we find
$$
\frac{1}{2}
c_0\kappa\delta^2\mu_1
\leq |\mu_1 G'_1(\bar{u})(u_e-\bar{u})|=|\hat{J}'_1(\bar u)(u_e-\bar u)|
\leq C\delta^2.
$$
This implies that $\mu_1\leq C$  (independent of $\delta$),  and similarly,  $\mu_2\leq C$.  

\smallskip

\noindent{\bf Step 2. } In this step, we establish the $L^p$ estimates for the deviations of  the 
optimal pairs. 
Set $p'=p/(p-1)$.  Then,  for  the index $q\in\{p', 2, p\}$ and  any $h\in L^p(\omega\times(0, T))$, 
by (\ref{App11}), the Sobolev embedding theorem and  the $L^q$ estimates for  parabolic equations,  we have
\begin{eqnarray}\label{NEWL10}
\begin{array}{rl}
&|Y^{\bar{u}}_h|_{W^{2,1}_q(Q)}+|W_h|_{W^{2,1}_q(Q)}+
|Y^{\bar{u}}_h(\cdot, T)|_{L^q(\Omega)}+|W_h(\cdot, T)|_{L^q(\Omega)}\leq C|h|_{L^q(\omega\times(0, T))};\\
&|Y^{\bar{u}}_h-W_h|_{W^{2,1}_q(Q)}+|Y^{\bar{u}}_h(\cdot, T)-W_h(\cdot, T)|_{L^q(\Omega)}
\leq C|\bar y-y_e|_{W^{2,1}_p(Q)}|h|_{L^q(Q)}.
\end{array}
\end{eqnarray}
Combining the above estimate with (\ref{NEWL11}) 
and the boundedness of  the multipliers from  Step 1  yields
\begin{eqnarray*}
&&\beta\Big|\int_0^T\int_\omega(\bar u-u_e)h dxdt\Big|
\leq C|\bar{y}-y_d|_{L^p(Q)}|Y^{\bar{u}}_h|_{L^{p'}(Q)}
+\mu_1 |\bar{y}(\cdot, T)-y_T(\cdot)|_{L^p(\Omega)}|Y^{\bar{u}}_h(\cdot, T)|_{L^{p'}(\Omega)}\\
&&\leq\! C\big(|\bar{y}-y_d|_{L^p(Q)}+|\bar{y}(\cdot, T)-y_T(\cdot)|_{L^p(\Omega)}\big)
|h|_{L^{p'}(\omega\times(0, T))}
\!\leq\! C(\delta+|\bar{y}-y_e|_{C(\overline{Q})})|h|_{L^{p'}(\omega\times(0, T))}.
\end{eqnarray*}
Since $L^p(\omega\times(0,T))$ is dense in $L^{p'}(\omega\times(0,T))$,
 a duality argument  together with the analogous estimate for $\bar v$ gives 
\begin{equation}\label{NEWL12}
 |\bar u-u_e|_{L^p(\omega\times(0,T))}
 +|\bar v-u_e|_{L^p(\omega\times(0,T))}
 \leq C\big(\delta+|\bar y-y_e|_{C(\overline Q)}
                   +|\bar Y-y_e|_{C(\overline Q)}\big).
\end{equation}

Further, by a compactness argument, for any  $\varepsilon>0$, there exists a constant $C_\varepsilon$ 
such that 
\begin{equation}\label{NEWL13}
|w|_{C(\overline{Q})}\leq\varepsilon |w|_{W^{2,1}_p(Q)}+
C_\varepsilon |w|_{L^2(Q)}, \ \forall\ w\in W^{2,1}_p(Q).
\end{equation}
By (\ref{NEWL12}), (\ref{NEWL13}) and (\ref{61}),  for any $\varepsilon>0$, there exists a $C_\varepsilon>0$ 
such that 
\begin{eqnarray*}
&&|\bar u-u_e|_{L^p(\omega\times(0,T))}
 +|\bar v-u_e|_{L^p(\omega\times(0,T))}
 \leq C\varepsilon (|\bar y-y_e|_{W^{2,1}_p(Q)}+|\bar Y-y_e|_{W^{2,1}_p(Q)})
 +C_\varepsilon\delta\\
&&\leq C\varepsilon (|\bar u-u_e|_{L^p(\omega\times(0, T))}+|\bar v-u_e|_{L^p(\omega\times(0, T))})+C_\varepsilon\delta.
\end{eqnarray*}
We choose and fix a sufficiently small $\varepsilon$ so that $C\varepsilon<1/2$,  
and  apply  the estimates for  strong solutions to (\ref{aeq11L}). Consequently,
\begin{equation}\label{NEWL14}
|\bar u-u_e|_{L^p(\omega\times(0,T))}
 +|\bar v-u_e|_{L^p(\omega\times(0,T))}
 +|\bar y-y_e|_{W^{2,1}_p(Q)}+|\bar Y-y_e|_{W^{2,1}_p(Q)}\leq C\delta.
\end{equation}

\noindent{\bf Step 3. }  In this step, we establish the second-order error estimate for the 
optimal controls. 
First, by (\ref{App22}) and (\ref{NEWL14}), we have 
\begin{eqnarray}\label{NEWL88}
\begin{array}{rl}
&|\bar{y}-Y(\cdot, \cdot; \bar{u})|_{W^{2,1}_p(Q)}\leq C\delta^2;\\[2mm]
&\displaystyle|G_1(\bar{u})-G_2(\bar{u})|=
\frac{1}{2}\Big|\int_{\Omega}[\bar{y}(x, T)+Y(x, T; \bar{u})-2y_T(x)][\bar{y}(x, T)-Y(x, T; \bar{u})]dx\Big|
\leq C\delta^3.
\end{array}
\end{eqnarray}
By calculation, 
\begin{eqnarray*}
&&\big[\hat{J}'_1(\bar u)-\hat{J}'_2(\bar{u})\big]h\\
 &&=\alpha\int_Q[\bar y(x, t)-Y(x, t; \bar u)]W_h dxdt
 +\alpha\int_Q[\bar y(x, t)-y_d(x, t)][Y_h^{\bar u}(x, t)-W_h(x, t)]dxdt,\\
&&\big[G_1'(\bar u)-G_2'(\bar u)\big]h\\
 &&=\int_\Omega[\bar y(x, T)-Y(x,T;\bar u)]W_h(x, T) dx
 +\int_\Omega[\bar y(x, T)-y_T(x)][Y_h^{\bar u}(x, T)-W_h(x, T)] dx.
\end{eqnarray*}
Hence, by (\ref{NEWL10}), for $q\in\{2, p'\}$,
\begin{equation}\label{NEWL15}
\Big|\big[\hat{J}'_1(\bar u)-\hat{J}'_2(\bar{u})\big]h\Big|
+\Big|\big[G_1'(\bar u)-G_2'(\bar u)\big]h\Big|\leq C\delta^2 |h|_{L^q(\omega\times(0, T))}.
\end{equation}
Combining this with (\ref{NEWL4}) yields
\begin{equation}\label{NEWL16}
\Big|
[\hat{J}'_2(\bar u)-\hat{J}'_2(\bar v)]h+\mu_1 G'_2(\bar u)h-\mu_2 G'_2(\bar v)h
\Big|\leq C\delta^2  |h|_{L^q(\omega\times(0, T))}.
\end{equation}

 Since 
$Y(\cdot,\cdot;\bar u)-\bar Y(\cdot, \cdot)=W_{\bar{u}-\bar{v}}(\cdot, \cdot)$, 
we have
\begin{eqnarray}\label{NEWL18}
 \begin{array}{rl}
 &\displaystyle\big[\hat{J}'_2(\bar u)-\hat{J}'_2(\bar v)\big]h
 =\beta\int_0^T \int_\omega(\bar{u}-\bar{v})h dxdt
   +\alpha\int_Q W_{\bar{u}-\bar{v}}W_h dxdt,\\
 &\displaystyle [G_2'(\bar u)-G_2'(\bar v)]h
 =\int_\Omega W_{\bar{u}-\bar{v}}(x, T)W_h(x, T) dx.
 \end{array}
\end{eqnarray} 
By (\ref{NEWL10}), 
\begin{equation}\label{NEWL20}
\big|\big[\hat{J}'_2(\bar u)-\hat{J}'_2(\bar v)\big]h\big|+
\big|[G_2'(\bar u)-G_2'(\bar v)]h\big|
\leq C|\bar{u}-\bar{v}|_{L^2(\omega\times(0, T))} |h|_{L^2(\omega\times(0, T))}. 
\end{equation}

Notice that 
\begin{align*}
 \mu_1G_2'(\bar u)-\mu_2G_2'(\bar v)
 &=(\mu_1-\mu_2)G_2'(\bar u)+\mu_2[G_2'(\bar u)-G_2'(\bar v)]\\
 &=(\mu_1-\mu_2)G_2'(\bar v)+\mu_1[G_2'(\bar u)-G_2'(\bar v)] .
\end{align*}
Hence,  by (\ref{NEWL16}) and  (\ref{NEWL20}), 
$$
|\mu_1-\mu_2|\big(|G'_2(\bar{v})h|+
|G'_2(\bar{u})h|\big)\leq  C\delta^2|h|_{L^2(\omega\times(0, T))}+C|\bar{u}-\bar{v}|_{L^2(\omega\times(0, T))} |h|_{L^2(\omega\times(0, T))}, 
$$
which, together with (\ref{NEWL15}), implies 
$$
|\mu_1-\mu_2|
|G'_1(\bar{u})h|\leq  C\delta^2|h|_{L^2(\omega\times(0, T))}+
C|\bar{u}-\bar{v}|_{L^2(\omega\times(0, T))} |h|_{L^2(\omega\times(0, T))}.
$$
If $\mu_1>0$, then $G_1(\bar u)=0$. Taking $h=u_e-\bar u$,  and
applying  Lemma \ref{lemmaL1} and (\ref{61}) gives
$$
 \frac{1}{2} c_0\kappa\delta^2|\mu_1-\mu_2|
 \leq C\delta\big(\delta^2+|\bar{u}-\bar{v}|_{L^2(\omega\times(0, T))}\big).
$$
If $\mu_2>0$, taking $h=u_e-\bar v$ instead yields
\begin{equation}\label{NEWL22}
 \delta|\mu_1-\mu_2|\leq C\big(\delta^2+|\bar{u}-\bar{v}|_{L^2(\omega\times(0, T))}\big).
\end{equation}

Next, since $G_2$ is quadratic, we have
$$
 G_2'(\bar u)(\bar{u}-\bar{v})=G_2(\bar u)-G_2(\bar v)
   +\frac{1}{2}|W_{\bar{u}-\bar{v}}(\cdot, T)|_{L^2(\Omega)}^2,$$
 $$G_2'(\bar v)(\bar{u}-\bar{v})=G_2(\bar u)-G_2(\bar v)
   -\frac{1}{2}|W_{\bar{u}-\bar{v}}(\cdot, T)|_{L^2(\Omega)}^2, 
$$
and therefore, 
$$\mu_1G_2'(\bar u)(\bar{u}-\bar{v})-\mu_2G_2'(\bar v)(\bar{u}-\bar{v})
 =(\mu_1-\mu_2)[G_2(\bar u)-G_2(\bar v)]
 +\frac{1}{2}(\mu_1+\mu_2)|W_{(\bar{u}-\bar{v})}(\cdot, T)|_{L^2(\Omega)}^2.
$$
By the optimality conditions, 
$$
 (\mu_1-\mu_2)[G_1(\bar u)-G_2(\bar v)]
 =-\mu_2G_1(\bar u)-\mu_1G_2(\bar v)\geq0 .
$$
Consequently, by (\ref{NEWL88}),
$$
 \mu_1G_2'(\bar u)(\bar{u}-\bar{v})-\mu_2G_2'(\bar v)(\bar{u}-\bar{v})
\geq (\mu_1-\mu_2)[G_2(\bar{u})-G_1(\bar{u})]
 \geq -C\delta^3|\mu_1-\mu_2|.
$$
Combining this bound with (\ref{NEWL16}), (\ref{NEWL18}) and 
(\ref{NEWL22}),
we obtain
$$
 \beta|\bar{u}-\bar{v}|_{L^2(\omega\times(0,T))}^2
 \!+\!\alpha|W_{\bar{u}-\bar{v}}|_{L^2(Q)}^2
\!\leq\! C\delta^2|\bar{u}\!-\!\bar{v}|_{L^2(\omega\times(0,T))}
       \!+\!C\delta^3|\mu_1\!-\!\mu_2|
 \!\leq\! C\delta^2|\bar{u}\!-\!\bar{v}|_{L^2(\omega\times(0,T))}\!+\!C\delta^4 .
$$
Applying Young's inequality and then using (\ref{NEWL22}), we obtain 
\begin{equation}\label{NEWL33}
 |\bar{u}-\bar{v}|_{L^2(\omega\times(0,T))}\leq C\delta^2\ \mbox{ and }\ 
 |\mu_1-\mu_2|\leq C\delta.
\end{equation}

\smallskip

\noindent\textbf{Step 4.} Finally, we establish the $L^p$ error estimates. Notice that
$$
 \mu_1G_2'(\bar u)h\!-\!\mu_2G_2'(\bar v)h\!=\!\mu_1\int_\Omega W_{\bar{u}-\bar{v}}(x, T)W_h(x, T)dx
 +(\mu_1\!-\!\mu_2)\int_\Omega[\bar Y(x, T)-y_T(x)]W_h(x, T)dx.
$$
It follows from (\ref{NEWL18}), (\ref{NEWL16}),  (\ref{NEWL10}), (\ref{NEWL14}) and (\ref{NEWL33}) that
\begin{eqnarray*}
 &&\beta\Big|\int_0^T \int_\omega (\bar{u}-\bar{v}) h dxdt\Big|=
 \Big|
 [\hat{J}'_2(\bar{u})-\hat{J}'_2(\bar{v})]h-\alpha\int_Q W_{\bar{u}-\bar{v}}W_h dxdt
 \Big|\\
&&\leq C\delta^2 |h|_{L^{p'}(\omega\times(0, T))}+
|\mu_1 G'_2(\bar{u})h-\mu_2 G'_2(\bar{v})h|
+C|W_{\bar{u}-\bar{v}}|_{L^p(Q)}|W_{h}|_{L^{p'}(Q)}\\
&&\leq C(\delta^2+|W_{\bar{u}-\bar{v}}|_{C(\overline{Q})})
|h|_{L^{p'}(\omega\times(0, T))}+
|\mu_1-\mu_2| |\bar{Y}(\cdot, T)-y_T(\cdot)|_{L^p(\Omega)}
|h|_{L^{p'}(\omega\times(0, T))}\\
&&\leq C(\delta^2+|W_{\bar{u}-\bar{v}}|_{C(\overline{Q})})
|h|_{L^{p'}(\omega\times(0, T))}.
\end{eqnarray*}
This, together with (\ref{NEWL13}) and the estimates for (\ref{aeq1*!}), implies 
that for any $\epsilon>0$, there exists a $C_\epsilon>0$ such that
\begin{align*}
& |\bar{u}-\bar{v}|_{L^p(\omega\times(0,T))}
 \leq C\delta^2+C\epsilon|W_{\bar{u}-\bar{v}}|_{W_p^{2,1}(Q)}
       +C_\epsilon|W_{\bar{u}-\bar{v}}|_{L^2(Q)}\\
 &\leq C_\epsilon\delta^2+C\epsilon|\bar{u}-\bar{v}|_{L^p(\omega\times(0,T))},
\end{align*}
where we used (\ref{NEWL33}) in the last inequality.
Choosing $\epsilon$ sufficiently small gives
$|\bar u-\bar v|_{L^p(\omega\times(0,T))}\leq C\delta^2$.
Finally, by (\ref{NEWL88}),
$$
 |\bar y-\bar Y|_{W_p^{2,1}(Q)}
 \leq|\bar y-Y(\cdot,\cdot;\bar u)|_{W_p^{2,1}(Q)}
     +|W_{\bar u-\bar v}|_{W_p^{2,1}(Q)}
 \leq C\delta^2+C|\bar u-\bar v|_{L^p(\omega\times(0,T))}
 \leq C\delta^2 .
$$
This completes the proof of Theorem \ref{th2}. \endpf

%%%%%%%%%%%%

\end{document}